\pdfoutput=1
\documentclass{article}
\usepackage{amsmath,amsthm,amssymb,xcolor,url,booktabs,mathtools}
\usepackage{enumitem,etoolbox}
\usepackage{placeins,array,longtable}

\usepackage{hyperref}
\usepackage[T1]{fontenc}
\usepackage[textwidth=17cm, textheight=22cm, bottom=30mm]{geometry}

\newtheorem{theorem}{Theorem}

\newtheorem{corollary}[theorem]{Corollary}
\newtheorem{proposition}[theorem]{Proposition}

\newtheorem{problem}{Problem}

\newcommand{\OD}{\mathrm{OD}}
\newcommand{\Z}{\mathbb{Z}}
\newcommand{\F}{\mathbb{F}}
\newcommand{\PAF}{P}
\newcommand{\T}{^{\mathsf T}}

\AtBeginDocument{\let\mod\bmod}

\title{Skew and symmetric Hadamard matrices}
\author{Dragomir \v{Z}. \DJ okovi\'c\thanks{Department of Pure Mathematics, University of Waterloo, Ontario, Canada. \texttt{dragomir@rogers.com}}
  \qquad Ilias S. Kotsireas\thanks{Wilfrid Laurier University, Waterloo, Ontario, Canada. \texttt{ikotsire@wlu.ca}}
  \qquad Kishan Kumar\thanks{Generalised Superintelligence. \texttt{kishan@generalised.si}}
  \\[1ex]
  P\'adraig \'O Cath\'ain\thanks{\'Udar\'as na Gaeltachta, Ireland. \texttt{p.ocathain@gmail.com}}
  \qquad Jennifer Seberry\thanks{School of Computing and Information Technology, University of Wollongong, Australia. \texttt{j.seberry@uow.edu.au}}}
\date{}

\begin{document}
\maketitle

\begin{abstract}
A Hadamard matrix $H$ is skew if $H + H\T = 2I$ and symmetric if $H = H\T$. Matrices of both kinds are conjectured to exist at every order divisible by $4$, and both arise as inputs to recursive constructions of Hadamard matrices. We survey the known constructions, and tabulate the existence of skew and symmetric Hadamard matrices of every order up to $10\,000$, updating the census produced by \DJ okovi\'c and Seberry in May 2025.

MSC: 05B20, 15B34
\end{abstract}

%======================================================================
\section{Introduction}
%======================================================================

A Hadamard matrix of order $n$ is an $n \times n$ matrix $H$ with entries $\pm 1$ and $HH\T = nI_n$. It is \emph{skew} if $H + H\T = 2I_n$ and \emph{symmetric} if $H = H\T$. Paley's constructions give skew matrices of order $q + 1$ for prime powers $q \equiv 3 \bmod 4$ and symmetric matrices of order $2(q+1)$ for prime powers $q \equiv 1 \bmod 4$ \cite{Paley1933}. Seberry conjectured that a skew Hadamard matrix exists at every order divisible by $4$, and \DJ okovi\'c expects symmetric Hadamard matrices of propus type (see Section~\ref{sec:arrays}) at every order $4v$ with $v$ odd \cite{KoukouvinosSkew,Djokovic2022}.

In May 2025, Seberry and \DJ okovi\'c produced a census of skew and symmetric Hadamard matrices of order $4v$ where $v < 2500$ is odd: it lists $737$ values of $v$ with no skew Hadamard matrix of order $4v$ known and $595$ with no symmetric one. At the time of writing $629$ and $483$ open orders remain, the smallest being $404$ $(v = 101)$ for skew Hadamard matrices and $428$ $(v = 107)$ for symmetric Hadamard matrices. New infinite families were constructed by one of the authors \cite{Kumar2026paper}. Russo and Vincent \cite{RussoVincent2026} and Schumer \cite{Schumer2026} found further matrices by computer search, and new families were constructed by Kline \cite{Kline2026census, Kline2026, Kline2026skew, Kline2026quartics, Kline2026twofield, Kline2026oddpowers, Kline2026skew146, Kline2026expbounds} and \DJ okovi\'c \cite{Djokovic2025}. Kolpakov showed that for every odd $v$ there is a symmetric Hadamard matrix of order $2^tv$ for some $t$ \cite{Kolpakov2026short}. Several of these results, among them those of Kumar, Kline and Kolpakov, have not been refereed. We are satisfied that they are correct, and for every order in Table~\ref{tab:new} we constructed a matrix and verified by exact computation, with code written independently of the sources, that it is a skew or symmetric Hadamard matrix, as appropriate. We extend the tables to all orders $n \le 10\,000$, adding the orders divisible by $8$; in this range $769$ orders are open for skew matrices and $666$ for symmetric ones. Section~\ref{sec:basic} describes the known constructions, Section~\ref{sec:ingredients} their inputs, and Section~\ref{sec:tables} lists the open orders.

%======================================================================
\section{Constructions}\label{sec:basic}
%======================================================================

We follow the notation of the survey of Hadamard matrices of order at most $10\,000$ by Egan, Kotsireas, London and \'O Cath\'ain \cite{EganKotsireasLondonOCathain2026}. The identity and all-ones matrices of order $n$ are $I_n$ and $J_n$, and $j$ is the all-ones row vector, with sizes clear from context. For an abelian group $G$ of order $v$ and $f \colon G \to \{\pm 1\}$, the \emph{group-developed} matrix $[f]$ has entries $[f]_{x,y} = f(y - x)$, and $R$ is the matrix of the map $x \mapsto -x$. For $G = \Z_v$ the matrix $[f]$ is circulant and $R$ has ones on the back-diagonal. Group-developed matrices commute, $R[f]R = [f]\T$, and $[f]R$ is symmetric. The \emph{periodic autocorrelation} of $f$ is $\PAF_f(d) = \sum_{x \in G} f(x)f(x+d)$.

A \emph{conference matrix} of order $n$ is a matrix $C$ with zero diagonal, entries $\pm 1$ off the diagonal, and $CC\T = (n-1)I_n$. A matrix $W$ of order $m$ with zero diagonal, entries $\pm 1$ off the diagonal, $WW\T = mI_m - J_m$ and $WJ_m = 0$ is a \emph{core}. Matrices $X$ and $Y$ are \emph{amicable} if $XY\T = YX\T$. \emph{Amicable Hadamard matrices} are a skew Hadamard matrix $M$ and a symmetric Hadamard matrix $N$ that are amicable. An \emph{orthogonal design} $\OD(n; u_1, \dots, u_s)$ is a matrix $X$ of order $n$ with entries in $\{0, \pm x_1, \dots, \pm x_s\}$ such that $XX\T = (\sum_i u_i x_i^2) I_n$ for commuting variables $x_i$; it is of \emph{skew type} if $x_1$ is the only variable on the diagonal and $X - x_1 I_n$ is skew-symmetric, and \emph{symmetric} if $X = X\T$. A \emph{quaternary conference matrix} $U$ of order $n$ has zero diagonal, entries in $\{\pm 1, \pm i\}$ off the diagonal, and $UU^* = (n-1)I_n$.

Negating a row and the corresponding column preserves skewness and symmetry, and multiplying rows and columns by suitable signs normalises a skew Hadamard matrix to $\left(\begin{smallmatrix} 1 & j \\ -j\T & I + W \end{smallmatrix}\right)$ and a symmetric conference matrix to $\left(\begin{smallmatrix} 0 & j \\ j\T & Q \end{smallmatrix}\right)$, with $W$ a skew-symmetric core and $Q$ a symmetric core. Equivalence of Hadamard matrices does not in general preserve either property. Delsarte, Goethals and Seidel proved that every conference matrix of order $n \equiv 0 \bmod 4$ is equivalent to a skew-symmetric one, and every conference matrix of order $n \equiv 2 \bmod 4$ to a symmetric one \cite{DelsarteGoethalsSeidel1971}. So for $4 \mid n$ a skew Hadamard matrix of order $n$ exists if and only if a conference matrix of order $n$ exists. A conference matrix of order $n \equiv 2 \bmod 4$ exists only if $n - 1$ is a sum of two squares \cite{Belevitch1950}.

\subsection{Paley matrices and products}

For an odd prime power $q$, let $\chi$ be the quadratic character of $\F_q$ with $\chi(0) = 0$, and $Q = (\chi(y-x))_{x,y \in \F_q}$.

\begin{theorem}[Paley \cite{Paley1933}; Goethals--Seidel \cite{GoethalsSeidel1967}]\label{thm:paley}
Let
\[
  S = \begin{pmatrix} 0 & j \\ \chi(-1)\, j\T & Q \end{pmatrix}.
\]
If $q \equiv 3 \bmod 4$, then $I + S$ is a skew Hadamard matrix of order $q + 1$. If $q \equiv 1 \bmod 4$, then $S$ is a symmetric conference matrix, and for any symmetric conference matrix $C$ of order $m$,
\[
  C \otimes \begin{pmatrix} + & + \\ + & - \end{pmatrix}
    + I_{m} \otimes \begin{pmatrix} + & - \\ - & - \end{pmatrix}
\]
is a symmetric Hadamard matrix of order $2m$.
\end{theorem}

\begin{theorem}[Wallis \cite{WallisAmicable1971}]\label{thm:amicable-paley}
Let $q \equiv 3 \bmod 4$, let $S$ be as in Theorem~\ref{thm:paley}, and let $P = (1) \oplus (-R)$, with $R$ the matrix of $x \mapsto -x$ on $\F_q$. Then $PSP = -S$, so that $xP + ySP$ is a symmetric $\OD(q+1; 1, q)$, and $I + S$ and $P + SP$ are amicable Hadamard matrices.
\end{theorem}

Belevitch showed that a skew-symmetric core $W$ of order $m$ gives a symmetric core $W \otimes W + I \otimes J - J \otimes I$ of order $m^2$ \cite{Belevitch1968}; the same formula applies to a symmetric core, and Turyn extended this to powers \cite{Turyn1971}, so that a conference matrix of order $m + 1$ gives one of order $m^e + 1$ for all $e \ge 1$, symmetric if $m \equiv 1 \bmod 4$ or $e$ is even. Mathon, Seberry and Whiteman, and computer searches give further symmetric conference matrices (Table~\ref{tab:symmetric}).

\begin{theorem}[Wallis \cite{WallisStreetWallis1972, SeberryAsymptotic}; Williamson \cite{Williamson1944} for the pairs of Theorem~\ref{thm:amicable-paley}]\label{thm:wallis-product}
Let $I + S$ be a skew Hadamard matrix of order $h$, and let $M$, $N$ be amicable Hadamard matrices of order $m$. Then $I_h \otimes M + S \otimes N$ is a skew Hadamard matrix of order $hm$.
\end{theorem}

The matrices $\left(\begin{smallmatrix} + & + \\ - & + \end{smallmatrix}\right)$ and $\left(\begin{smallmatrix} + & + \\ + & - \end{smallmatrix}\right)$ are amicable, so a skew Hadamard matrix of order $h$ gives one of order $2h$ \cite{Wallis1971skew92}. If $M_i = I + S_i$ and $N_i$ are amicable of orders $m_i$, then $I \otimes M_2 + S_1 \otimes N_2$ and $N_1 \otimes N_2$ are amicable of order $m_1m_2$ \cite{WallisAmicable1971}, so amicable Hadamard matrices exist at all orders $2^t \prod_i (q_i + 1)$ with $q_i \equiv 3 \bmod 4$ prime powers. A Kronecker product of symmetric Hadamard matrices is symmetric. A skew or symmetric matrix of order $4v$ gives those of all orders $2^t v$, $t \ge 2$. Seberry and Yamada list the orders at which amicable Hadamard matrices are known \cite[\S 9.6]{Seberry:Yamada:2020}.

\begin{theorem}[Kline \cite{Kline2026twofield, Kline2026oddpowers}]\label{thm:kline-qcm}
Let $q \equiv 3 \bmod 4$ be a prime power. Let $k = p + 1$ with $p \equiv 5 \bmod 8$ a prime power, or let $k = 2t$ or $k = (2t - 1)^e + 1$ with $e$ odd, where $t$ is odd and there are circulant $\{\pm 1\}$-matrices $A_1, \dots, A_4$ of order $t$ with $\sum_i A_iA_i\T = 4tI_t$ and $A_1 - I$, $A_2 - I$ skew-symmetric. Then there are skew Hadamard matrices of orders $k(q + 1)$ and $2k$.
\end{theorem}

The matrix is $I_k \otimes A + B \otimes S + D \otimes T$. Here $B + iD$ is a skew-symmetric quaternary conference matrix of order $k$: for $k = p + 1$ it has entries $\psi(x - y)$, $\psi$ a quartic character of $\F_p$, bordered by a row of $1$s and a column of $-1$s; for $k = 2t$ it is assembled from $A_1, \dots, A_4$; and Turyn's construction takes one of order $k$ to one of order $(k - 1)^e + 1$ \cite{Turyn1971}. The matrices $A$, $S$, $T$, of order $2$ or $q + 1$, are a skew and two symmetric Hadamard matrices with $AS\T = SA\T$, $AT\T = TA\T$ and $ST\T = -TS\T$. For order $q + 1$, $A$ is Paley's matrix, $S = RA$ and $T = CRA$, where $R$ and $C$ are the signed permutation matrices by which $\left(\begin{smallmatrix} 1 & 0 \\ 0 & -1 \end{smallmatrix}\right)$ and $\left(\begin{smallmatrix} 0 & -1 \\ 1 & 0 \end{smallmatrix}\right)$ act on the projective line over $\F_q$, with signs given by the quadratic character; this is Pender's quartic array \cite[\S 6.1]{Pender2020} with these blocks.

\subsection{Arrays}\label{sec:arrays}

A subset $X$ of an additively written abelian group $G$ is \emph{symmetric} if $-X = X$ and \emph{skew} if $G$ is the disjoint union of $X$, $-X$ and $\{0\}$. Four subsets of $G$ of sizes $k_1, \dots, k_4$ form a \emph{Goethals--Seidel difference family} if every non-zero element of $G$ arises $\lambda$ times in total as a difference of two elements of the same subset and $k_1 + k_2 + k_3 + k_4 = v + \lambda$ \cite{DjokovicKotsireas2018GS}. Equivalently, the four functions equal to $-1$ on a subset and $1$ off it have periodic autocorrelations summing to $0$ at every $d \ne 0$.

\begin{theorem}[Goethals--Seidel \cite{GoethalsSeidel1970}; Wallis--Whiteman \cite{WallisWhiteman1972}]\label{thm:gs-skew}
Let $A, B, C, D$ be group-developed $\{\pm 1\}$-matrices over $G$ with $AA\T + BB\T + CC\T + DD\T = 4vI_v$, and suppose that $A - I$ is skew-symmetric. Then
\[
  \begin{pmatrix}
     A & BR & CR & DR \\
    -BR & A & D\T R & -C\T R \\
    -CR & -D\T R & A & B\T R \\
    -DR & C\T R & -B\T R & A
  \end{pmatrix}
\]
is a skew Hadamard matrix of order $4v$.
\end{theorem}

The special case with $B$, $C$, $D$ symmetric is that of \emph{good matrices}, introduced by J.~Wallis \cite{Wallis1971skew92}. For symmetric matrices Balonin found the propus array.

\begin{theorem}[Seberry--Balonin \cite{SeberryBalonin2017}]\label{thm:propus}
Let $A, B, D$ be group-developed $\{\pm 1\}$-matrices over $G$ with $AA\T + 2BB\T + DD\T = 4vI_v$ and $A = A\T$. Then
\[
  \begin{pmatrix}
    -A & BR & BR & DR \\
    BR & RD & A & -RB \\
    BR & A & -RD & RB \\
    DR & -RB & RB & A
  \end{pmatrix}
\]
is a symmetric Hadamard matrix of order $4v$.
\end{theorem}

With $R$ replaced by $I$, the same array is a symmetric Hadamard matrix whenever $A$, $B$, $D$ are symmetric, pairwise commuting $\{\pm 1\}$-matrices with $A^2 + 2B^2 + D^2 = 4vI$ \cite{SeberryBalonin2017}. \emph{Williamson matrices} are four symmetric circulant $\{\pm 1\}$-matrices $A$, $B$, $C$, $D$ of order $v$ with $A^2 + B^2 + C^2 + D^2 = 4vI$, and \emph{Williamson-type matrices} are four pairwise amicable $\{\pm 1\}$-matrices with $AA\T + BB\T + CC\T + DD\T = 4vI$. Turyn's Williamson matrices of order $(q+1)/2$ \cite{Turyn1972} are of this kind. A \emph{propus difference family} is a Goethals--Seidel difference family with two equal blocks and a symmetric block among the other two. For $q \equiv 3 \bmod 8$, Xia, Xia, Seberry and Wu gave propus difference families in $\Z_{(q+1)/4}$ whose fourth block is skew \cite{XiaXiaSeberryWu2005}.

Let $G$ be an abelian group of order $2m + 1$, and let $M$ be a skew subset of $G$. If there exists $N$ such that every non-zero element of $G$ arises $m - 1$ times as a difference of two elements of $M$ or of two elements of $N$, then $M$, $N$ are \emph{Szekeres difference sets}, \cite{Szekeres1969}. 

\begin{theorem}[Wallis, Street and Wallis \cite{WallisStreetWallis1972}]\label{thm:szekeres-array}
 Let $X$ and $Y$ be $\{\pm 1\}$-matrices indexed by Szekeres difference sets in $G$, with $X_{a,b} = 1$ when $b - a \in M$ and $Y_{a,b} = 1$ when $a + b \in N$. Then
\[
 \left(\def\arraystretch{1.2}\begin{array}{cc|cc}
     + & + & j & j\\
     - & + & j & -j\\ \hline
    -j\T & -j\T & -X & -Y\\
    -j\T & j\T & Y & -X
  \end{array}\right)
\]
is a skew Hadamard matrix of order $4(m + 1)$.
\end{theorem}

Szekeres difference sets are precisely Legendre pairs in which one block is skew, \cite{EganKotsireasLondonOCathain2026}. Wallis and Whiteman gave the corresponding array of order $8(m+1)$, which takes four subsets of $G$ of size $m$, every non-zero element of $G$ arising $2(m-1)$ times in total as a difference of two elements of the same subset, \cite{WallisWhiteman1972}.

\begin{theorem}[Kumar {\cite[Lemma~7.1]{Kumar2026paper}}]\label{thm:bordered-propus}
Let $A, B, D$ be group-developed $\{\pm 1\}$-matrices over $G$ of order $m$ with $AA\T + 2BB\T + DD\T = 4(m+1)I_m - 4J_m$ and $A = A\T$. Let $P$ be the array of Theorem~\ref{thm:propus}, let $S$ be the $4 \times 4$ matrix of the row sums of the blocks of $P$, and let $K$ be a Hadamard matrix of order $4$ such that $L = -\frac14 KSK\T$ has entries $\pm 1$. Then
\[
  \begin{pmatrix} L & K \otimes j \\ K\T \otimes j\T & P \end{pmatrix}
\]
is a symmetric Hadamard matrix of order $4(m + 1)$.
\end{theorem}

A \emph{quaternary Legendre pair} of length $\ell$ is a pair of circulant $\{\pm 1, \pm i\}$-matrices $U$, $W$ of order $\ell$ with $UU^* + WW^* = (2\ell + 2)I_\ell - 2J_\ell$ \cite{KotsireasWinterhof2024}. If $U$ is real and $W$ symmetric, then $W = \frac12((1+i)X + (1-i)Y)$ for symmetric circulant $\{\pm 1\}$-matrices $X$, $Y$, so $WW^* = \frac12(X^2 + Y^2)$ and $(A, B, D) = (X, U, Y)$ satisfies the hypothesis of Theorem~\ref{thm:bordered-propus} with $m = \ell$ \cite{Kumar2026paper}. Verma's pair of length $64$ \cite{Verma2026lp} is of this kind and gives a symmetric Hadamard matrix of order $260$.

\subsection{Families}

\begin{theorem}[Szekeres \cite{Szekeres1969, Szekeres1971}; Whiteman \cite{Whiteman1971}; Momihara--Xiang \cite{MomiharaXiang2018}]\label{thm:szekeres}
Let $p \equiv 5 \bmod 8$ be a prime and $a \ge 1$. Then there is a skew Hadamard matrix of order $2(p^a + 1)$.
\end{theorem}

\begin{theorem}[Spence \cite{Spence1975b}]\label{thm:spence}
Let $q$ be a prime power and $v = 1 + q + q^2$. If there are Szekeres difference sets in $\Z_v$, then there is a skew Hadamard matrix of order $4v$.
\end{theorem}

Such sets exist when $v$ is a prime with $v \equiv 3, 5, 7 \bmod 8$ and when $2v + 1$ is a prime power \cite{Spence1975b}.

\begin{theorem}[Spence {\cite[Cor.~2]{Spence1977b}}]\label{thm:spence-williamson}
If there is a conference matrix of order $m + 1$ with $m \equiv 1 \bmod 4$, then for every $r \ge 0$ there is a symmetric Hadamard matrix of order $2m^r(m+1)$.
\end{theorem}

Seberry and Yamada constructed symmetric Williamson-type matrices of order $2n + 1$ by bordering pairwise amicable matrices of order $n$ \cite[Lemma~26]{SeberryYamada1990}, following Miyamoto \cite{Miyamoto1991}. From a symmetric Hadamard matrix of order $(q-1)/2$, $q \equiv 1 \bmod 4$, they obtain such matrices of order $q$ \cite[Cor.~29(ii)]{SeberryYamada1990}, and so a symmetric Hadamard matrix of order $4q$; Seberry and Balonin note that Williamson-type matrices of this kind can be used in the propus array \cite[p.~351]{SeberryBalonin2017}. Their other choices of the amicable matrices in \cite[Lemma~26]{SeberryYamada1990} give the following.

\begin{corollary}[Seberry--Yamada {\cite[Cor.~27]{SeberryYamada1990}}; Seberry--Balonin {\cite[Cor.~1]{SeberryBalonin2017}}]\label{cor:q+2}
Let $q \equiv 1 \bmod 4$ be a prime power such that $(q+1)/2$ is a prime power or $(q+3)/2$ is the order of a symmetric conference matrix. Then there is a symmetric Hadamard matrix of order $4(q+2)$.
\end{corollary}

Corollary~1 of \cite{SeberryBalonin2017}, and \cite[\S 9.10.1]{Seberry:Yamada:2020} after it, state the order as $4(2q+1)$; Balonin and \DJ okovi\'c corrected it to $4(q+2)$ \cite{BaloninDjokovic2018}.

\begin{theorem}[{\cite[Thm.~B]{Kumar2026paper}}, from Kiyasu and Yamada \cite{Yamada1989}]\label{thm:sym-ky}
Let $q \equiv 5 \bmod 8$ be a prime power. If a skew Hadamard matrix of order $(q+3)/2$ exists, then a symmetric Hadamard matrix of order $4(q+2)$ exists.
\end{theorem}

\begin{theorem}[Seberry {\cite[Thm.~7]{SeberrySkew1978}}]\label{thm:seberry}
Suppose there are a skew-type $\OD(mn; 1, m, mn - m - 1)$ and amicable Hadamard matrices $M$, $N$ of order $n$, $M$ skew, such that for some signed permutation matrix $P$ the first rows of $PMP\T$ and $PNP\T$ are all $+1$. Then there is a skew Hadamard matrix of order $mn(n-1)$.
\end{theorem}

If $xP + yN$ is a symmetric $\OD(n; 1, n-1)$, then $I + PN$ is a skew Hadamard matrix, $P + N$ is a symmetric Hadamard matrix, and the two are amicable \cite[Thm.~9]{RobinsonSeberry1978}; when $P$ has a diagonal entry $1$, this pair satisfies the hypothesis of Theorem~\ref{thm:seberry}. Such designs come from Paley's matrices (Theorem~\ref{thm:amicable-paley}) and from propus difference families with a skew block, by an array of \DJ okovi\'c \cite[Thm.~1]{Djokovic2025}; the families of Abuzin, Balonin, \DJ okovi\'c and Kotsireas \cite{AbuzinBaloninDjokovicKotsireas2019} give $n = 52$, $76$, $100$, $124$ \cite{Kumar2026paper}. In Theorem~\ref{thm:seberry}, $(m, n) = (1, 28)$ gives order $756 = 4\cdot 189$ \cite{HadamardDatabase, Seberry2017OD}, and the skew-type designs with $m = 1$ of \cite{KoukouvinosSeberryG1993, GeorgiouKoukouvinos2002G} and with $m = 3$, $5$, $13$, $21$ give eight further orders \cite{Kumar2026paper}.

\begin{theorem}[\DJ okovi\'c \cite{Djokovic2025}; Kumar \cite{Kumar2026paper}; Kline \cite{Kline2026} for $r \ge 1$]\label{thm:od-plug}
Let $xP + yN$ be a symmetric $\OD(m; 1, m-1)$, and let $A$, $B$ be commuting symmetric $\{\pm 1\}$-matrices of order $s$ with $A^2 + (m-1)B^2 = msI_s$. Then $P \otimes A + N \otimes B$ is a symmetric Hadamard matrix of order $ms$. In particular, symmetric Hadamard matrices of orders $m$ and $m + 4$ give ones of orders $m(m-1)$ and $m(m+3)$. If $m = q + 1$ with $q \equiv 3 \bmod 4$ a prime power, $ms$ may be replaced by $q^rms$ for every $r \ge 1$.
\end{theorem}

Without the symmetry, the orders $m(m-1)$ and $m(m+3)$ are due to Williamson \cite{Williamson1944}, \cite[Cor.~1]{Williamson1947}, and the iteration to Seberry \cite{SeberrySkew}.

For $q \equiv 3 \bmod 8$, Paley's skew matrix $I + S$ of order $q + 1$ is partitioned into sixteen blocks of order $(q+1)/4$ \cite{Yamada1991}, and their Kronecker products with $T$-matrices of order $3$ (four circulant $\{0, \pm 1\}$-matrices with disjoint supports whose sum is a $\{\pm 1\}$-matrix and with $\sum_i T_iT_i\T = 3I$) give a Hadamard matrix of order $3(q+1)$ \cite[Thm.~4]{SeberryYamada1990}. With one pair of blocks transposed, this matrix is skew. The construction extends to $q \equiv 7 \bmod 8$ with negacyclic blocks in place of circulant ones.

\begin{theorem}[{\cite[Thm.~D]{Kumar2026paper}}]\label{thm:skew-3q}
For every prime power $q \equiv 3 \bmod 4$ there is a skew Hadamard matrix of order $3(q+1)$.
\end{theorem}

\begin{theorem}[{\cite[Thm.~A]{Kumar2026paper}}, from Yamada {\cite[Thm.~3]{Yamada1989}}]\label{thm:sym-q1}
Let $q \equiv 1 \bmod 8$ be a prime power. If a Hadamard matrix of order $(q-1)/2$ exists, then a symmetric Hadamard matrix of order $4q$ exists.
\end{theorem}

The theorem removes the condition of \cite[Cor.~29(ii)]{SeberryYamada1990} that the Hadamard matrix of order $(q-1)/2$ be symmetric. Since Hadamard matrices are known at all orders below $2396$ \cite{EganKotsireasLondonOCathain2026}, it gives a symmetric Hadamard matrix of order $4q$ for every prime power $q \equiv 1 \bmod 8$ with $4q \le 10\,000$.

Miyamoto's claim of symmetric Hadamard matrices of order $4q$, for $q\equiv 1 \mod 4$ a prime power, in the last sentence of \cite[Thm.~5]{Miyamoto1991} and restated in \cite[Cor.~35]{SeberryYamada1990}, is not proved there; \DJ okovi\'c and Seberry list the corresponding orders as open \cite{DjokovicSeberryCensus}.

\begin{theorem}[{\cite[Thm.~C]{Kumar2026paper}}]\label{thm:sym-pgp}
Let $q \equiv 1 \bmod 4$ be a prime power. If a Hadamard matrix $\left(\begin{smallmatrix} K_1 & K_2 \\ K_2 & K_1 \end{smallmatrix}\right)$ of order $q - 1$ exists, then a symmetric Hadamard matrix of order $4q$ exists.
\end{theorem}

A \emph{periodic Golay pair} of length $(q-1)/2$, two $\pm 1$ functions on an abelian group of that order whose periodic autocorrelations sum to $0$ at every $d \ne 0$, gives such a matrix, through the translation by an element of order $2$. Pairs of lengths $50$ \cite{Djokovic2011pgp, KotsireasKoukouvinos2008pgp}, $74$ \cite{DjokovicKotsireasPGP2015} and $194$ give $q = 101$, $149$, $389$; one of us found the first pairs of lengths $146$ and $194$ \cite{Kumar2026paper}. For $q \equiv 5 \bmod 8$ the theorem needs $(q-1)/4$ to be a sum of two squares, because $(K_1 \pm K_2)/2$ are weighing matrices of order $(q-1)/2 \equiv 2 \bmod 4$ and weight $(q-1)/4$ \cite{Raghavarao1960, GeramitaSeberry}.

\subsection{Constructions and the orders they reach}
Tables~\ref{tab:skew} and~\ref{tab:symmetric} list the constructions, together with the further families and the matrices found by computer search, and the number of orders $n \le 10\,000$ each reaches. They were produced by applying every construction, recursively, to all orders known on 6 December 2026, with conference orders taken from Brouwer's tables up to $1298$ \cite{BrouwerSRGtables}. An order reached by several constructions is counted under each. In the tables $q$ is a prime power and $p$ a prime. The codes are those of Table~\ref{tab:grid} in the appendix; a construction without a code reaches no order $4v$, $v$ odd, that another does not. GS denotes the Goethals--Seidel array. A \emph{conference order} is the order of a symmetric conference matrix, a \emph{skew} (\emph{symmetric}) \emph{order} one at which a skew (symmetric) Hadamard matrix exists, and an \emph{amicable order} one at which amicable Hadamard matrices exist.

% --- begin tables/tab_skew.tex ---
\begin{table}[htbp]
\centering\small
\caption{Constructions of skew Hadamard matrices and the number of orders $n \le 10\,000$ each reaches.}
\label{tab:skew}
\begin{tabular}{l>{\raggedright\arraybackslash}p{4.7cm}>{\raggedright\arraybackslash}p{8.6cm}r}
\toprule
Code & Construction & Orders & Count \\
\midrule
\multicolumn{4}{l}{\emph{Families}} \\[2pt]
P & Paley \cite{Paley1933} & $q + 1$, $q \equiv 3 \bmod 4$ & 625 \\
Z & Szekeres \cite{Szekeres1969} & $2(p^a + 1)$, $p \equiv 5 \bmod 8$, $a$ odd & 171 \\
C & Szekeres \cite{Szekeres1971}; Whiteman \cite{Whiteman1971} & $2(p^a + 1)$, $p \equiv 5 \bmod 8$, $a \equiv 2 \bmod 4$ & 6 \\
X & Momihara--Xiang \cite{MomiharaXiang2018} & $2(p^a + 1)$, $p \equiv 5 \bmod 8$, $4 \mid a$: $1252$ & 1 \\
S & Spence \cite{Spence1975b} & $4v$, $v = 1 + q + q^2$ prime $\equiv 3, 5, 7 \bmod 8$ or $2v + 1$ a prime power & 12 \\
K & Theorem~\ref{thm:skew-3q} & $3(q + 1)$, $q \equiv 3 \bmod 4$ & 243 \\
-- & Wallis--Whiteman \cite[Cor.~14]{WallisWhiteman1972}; Momihara--Xiang \cite{MomiharaXiang2018} & $4(q^e + 1)$, $q \equiv 9 \bmod 16$ & 55 \\
-- & Seberry--Yamada \cite[\S 9.3, SVIII]{Seberry:Yamada:2020} & $(|t| + 1)(q + 1)$, $q = s^2 + 4t^2 \equiv 5 \bmod 8$, $|t| + 1$ a skew order & 35 \\
-- & Amicable Hadamard matrices \cite[\S 9.6]{Seberry:Yamada:2020}, \cite{Kumar2026paper} & $2(q + 1)$ and $2^r(q + 1)$ as in \cite[AIII, AIV]{Seberry:Yamada:2020}; $52$, $76$, $100$, $124$ & 81 \\
-- & Turyn \cite{Turyn1971} & $m^e + 1$, $e \ge 3$ odd, $m + 1$ a skew order & 7 \\
\midrule
\multicolumn{4}{l}{\emph{Recursive constructions}} \\[2pt]
-- & Theorem~\ref{thm:wallis-product} & $hm$, $h$ a skew order, $m$ an amicable order; $m = 2$ is doubling & 966 \\
-- & Theorem~\ref{thm:kline-qcm} & $k(q + 1)$, $q \equiv 3 \bmod 4$, and $2k$, $k$ as in the theorem & 780 \\
-- & Wallis \cite[Cor.~9]{Wallis1970config} & $q(q + \varepsilon)(m - 1)$, $\varepsilon = 1, -3$, $q \equiv 3 \bmod 4$, $m$ an amicable order, $(m-1)(q + \varepsilon)/m$ a skew order & 19 \\
O & Theorem~\ref{thm:seberry} & $756$ & 1 \\
B & Theorem~\ref{thm:seberry}, new inputs \cite{Kumar2026paper} & 1716, 1900, 2652, 2772, 5700, 7956, 9828, 9900 & 8 \\
\midrule
\multicolumn{4}{l}{\emph{Computer search}} \\[2pt]
G & Good matrices \cite{Wallis1971skew92, Hunt1972, Szekeres1988, Djokovic1993good, GeorgiouKoukouvinosStylianou2002, DjokovicKotsireas2018GS, BrightDjokovicKotsireasGanesh2019, RussoVincent2026} & $4v$, $v \le 39$ odd; $172$, $180$, $212$, $220$, $228$, $244$, $508$ & 27 \\
D & \DJ okovi\'c and others (Table~\ref{tab:sources}) & 36 orders $4v$, $v$ odd & 36 \\
A & Kumar \cite{Kumar2026paper} & 46 orders $4v$, $v$ odd (Table~\ref{tab:new}) & 46 \\
H & Schumer \cite{Schumer2026} & $3676$ & 1 \\
R & Russo--Vincent \cite{RussoVincent2026} & $356$; 808, 856, 1416, 2360, 2696, 3352, 5336, 7496, 9672 & 10 \\
-- & Kline \cite{Kline2026skew, Kline2026quartics} & 2120, 4040, 5192, 5960, 6216 & 5 \\
-- & Kumar \cite{Kumar2026} & 1528, 2216, 2392, 4712 & 4 \\
\bottomrule
\end{tabular}
\end{table}
% --- end tables/tab_skew.tex ---
% --- begin tables/tab_symmetric.tex ---
\begin{table}[htbp]
\centering\small
\caption{Constructions of symmetric Hadamard matrices and the number of orders $n \le 10\,000$ each reaches.}
\label{tab:symmetric}
\begin{tabular}{l>{\raggedright\arraybackslash}p{4.7cm}>{\raggedright\arraybackslash}p{8.6cm}r}
\toprule
Code & Construction & Orders & Count \\
\midrule
\multicolumn{4}{l}{\emph{From a symmetric conference matrix of order $n/2$, Theorem~\ref{thm:paley}}} \\[2pt]
T & Paley \cite{Paley1933} & $2(q + 1)$, $q \equiv 1 \bmod 4$ & 355 \\
M & Mathon \cite{Mathon1978} & $2(q^2(q+2) + 1)$, $q \equiv 3 \bmod 4$, $q + 3$ a conference order & 3 \\
W & Seberry--Whiteman \cite{SeberryWhiteman1988} & $2(5 \cdot 9^{2t+1} + 1)$ & 2 \\
Q & Belevitch \cite{Belevitch1968}; Turyn \cite{Turyn1971} & 452, 2452, 3044, 4052, 5204, 6052, 7940, 8452 & 8 \\
-- & Search \cite{Gritsenko2021, Verma2026, BrouwerSRGtables} & 132, 172, 236, 308, 372, 812 & 6 \\
\midrule
\multicolumn{4}{l}{\emph{Other families}} \\[2pt]
P & Paley \cite{Paley1933}; Wallis \cite{WallisAmicable1971} & $q + 1$, $q \equiv 3 \bmod 4$ & 625 \\
-- & Amicable Hadamard matrices, as in Table~\ref{tab:skew} & & 81 \\
S & Theorem~\ref{thm:spence-williamson} & $2m^r(m+1)$, $r \ge 1$, $m \equiv 1 \bmod 4$, $m + 1$ a conference order & 18 \\
Y & Turyn \cite{Turyn1984} & $4 \cdot 9^e$ & 3 \\
Y & Muzychuk--Xiang \cite{MuzychukXiang} & $4m^4$, $m$ odd & 3 \\
H & Wallis--Whiteman \cite[Cor.~17]{WallisWhiteman1972} & $(q - 1)^2$, $q \equiv 3 \bmod 4$, $q - 1$ a conference order & 10 \\
U & Corollary~\ref{cor:q+2} & $4(q + 2)$, $q \equiv 1 \bmod 4$, $(q+1)/2$ a prime power or $(q+3)/2$ a conference order & 61 \\
A & Theorem~\ref{thm:sym-q1} & $4q$, $q \equiv 1 \bmod 8$ & 102 \\
B & Theorem~\ref{thm:sym-ky} & $4(q + 2)$, $q \equiv 5 \bmod 8$, $(q+3)/2$ a skew order & 87 \\
\midrule
\multicolumn{4}{l}{\emph{Recursive constructions}} \\[2pt]
-- & Kronecker product & $ab$, $a$ and $b$ symmetric orders; $b = 2$ is doubling & 1021 \\
G & Theorem~\ref{thm:od-plug}, $m(m-1)$ & $q(q + 1)$, $q \equiv 3 \bmod 4$; $5700$ & 15 \\
F & Theorem~\ref{thm:od-plug}, $m(m+3)$ & $(q + 1)(q + 4)$, $q \equiv 3 \bmod 4$, $q + 5$ a symmetric order & 14 \\
I & Theorem~\ref{thm:od-plug}, iterated & $q^{r+1}(q + 1)$ and $q^r(q + 1)(q + 4)$, $r \ge 1$, as for G and F & 19 \\
C & Theorem~\ref{thm:sym-pgp} & $404$, $596$, $1556$ & 3 \\
\midrule
\multicolumn{4}{l}{\emph{Computer search}} \\[2pt]
L & \DJ okovi\'c and others (Table~\ref{tab:sources}) & 116, 172, 188, 236, 268, 292, 372, 412, 436, 452, 508, 604, 764 & 13 \\
E & Kumar \cite{Kumar2026paper}; Verma \cite{Verma2026lp} & $260$, $532$, $732$, $876$ & 4 \\
J & Russo--Vincent \cite{RussoVincent2026} & $988$, $1036$, $1068$ & 3 \\
\bottomrule
\end{tabular}
\end{table}
% --- end tables/tab_symmetric.tex ---

%======================================================================
\section{Ingredients}\label{sec:ingredients}
%======================================================================

Table~\ref{tab:ingredients} lists the objects that the constructions of Section~\ref{sec:basic} take as input, the orders at which they are known to exist, and the smallest order at which their existence is open.

The orders $n$ at which a symmetric $\OD(n; 1, n-1)$ can exist are restricted as follows.

\begin{table}[htbp]\renewcommand{\arraystretch}{1.2}
\centering\small
\caption{Ingredients of the constructions.}
\label{tab:ingredients}
\begin{tabular}{>{\raggedright\arraybackslash}p{2.9cm}>{\raggedright\arraybackslash}p{3.0cm}>{\raggedright\arraybackslash}p{8.1cm}>{\raggedright\arraybackslash}p{1.3cm}}
\toprule
Ingredient & Used in & Known to exist & Smallest open \\
\midrule
Good matrices$^{*}$
  & Theorem~\ref{thm:gs-skew}
  & odd $v \le 39$; $43$, $45$, $53$, $55$, $57$, $61$, $127$ (Table~\ref{tab:skew})
  & $65$ \\
Amicable Hadamard matrices
  & Theorems~\ref{thm:wallis-product}, \ref{thm:seberry}
  & the orders listed in \cite[\S 9.6]{Seberry:Yamada:2020}, among them $2^t$ and $q + 1$, $q \equiv 3 \bmod 4$ \cite{WallisAmicable1971}; $52$, $76$, $100$, $124$ \cite{Kumar2026paper}
  & $36$ \\
Symmetric conference matrices$^{*}$
  & Theorems~\ref{thm:paley}, \ref{thm:spence-williamson}; Corollary~\ref{cor:q+2}; \cite[Cor.~17]{WallisWhiteman1972}
  & $q + 1$, $q \equiv 1 \bmod 4$ \cite{Paley1933}; the families of Mathon, Seberry--Whiteman, Belevitch and Turyn (Table~\ref{tab:symmetric}); $66$ \cite{Gritsenko2021}, $86$ \cite{Verma2026}, $118$, $154$, $186$, $406$ \cite{BrouwerSRGtables}
  & $146$ \\
Symmetric $\OD(m; 1, m-1)$
  & Theorem~\ref{thm:od-plug}
  & $q + 1$, $q \equiv 3 \bmod 4$ (Theorem~\ref{thm:amicable-paley}); $4w$ from a propus difference family of length $w$ with a skew block \cite[Thm.~1]{Djokovic2025}, $w = 13$, $19$, $25$, $31$ \cite{AbuzinBaloninDjokovicKotsireas2019, Kumar2026paper}
  & $64$ \\
Skew-type $\OD(mn; 1, m,$ $mn - m - 1)$
  & Theorem~\ref{thm:seberry}
  & $(m, n) = (1, 28)$ \cite{Seberry2017OD}; $(1, 52)$, $(1, 76)$, $(1, 100)$ \cite{KoukouvinosSeberryG1993, GeorgiouKoukouvinos2002G}; $(3, 20)$, $(3, 52)$, $(5, 20)$, $(13, 12)$, $(13, 28)$, $(21, 12)$ \cite{Kumar2026paper}
  & $(1, 196)$ \\
Skew-symmetric quaternary conference matrices
  & Theorem~\ref{thm:kline-qcm}
  & $p + 1$, $p \equiv 5 \bmod 8$; $2t$ for $t = 5$, $13$, $23$ \cite{Kline2026twofield}, $59$, $61$, $103$, $131$, $157$, $181$, $217$ \cite{Kline2026oddpowers}, $73$ \cite{Kline2026skew146}, and $t$ with circulant G-matrices \cite{KoukouvinosSeberryG1993, DjokovicKotsireas2018GS}; $m^e + 1$, $e$ odd, from order $m + 1$ \cite{Kline2026oddpowers}; every skew order
  & $98$ \\
Periodic Golay pairs$^{*}$
  & Theorem~\ref{thm:sym-pgp}
  & the lengths below $106$ given in \cite{LumsdenKotsireasBright2024}; $146$, $194$ \cite{Kumar2026paper}
  & $106$ \\
Quaternary Legendre pairs
  & Theorem~\ref{thm:bordered-propus}
  & lengths $(q-1)/2$, $q \equiv 1 \bmod 4$, and $2p$ with $2p - 1$ a prime power \cite{JedwabPender2025}; every even length up to $100$ except $70$, $76$, $88$, $92$, $94$, $100$ \cite{KotsireasWinterhof2024, KotsireasKoutschanWinterhof2025, Lebedev2026, Verma2026lp}
  & $70$ \\
\bottomrule
\end{tabular}

\smallskip
\parbox{\textwidth}{\footnotesize $^{*}$Good matrices do not exist at $41$, $47$, $49$ \cite{DjokovicKotsireas2018GS}, $51$, $63$, $69$ \cite{BrightDjokovicKotsireasGanesh2019}, $59$ and $67$ \cite{RussoVincent2026}. A symmetric conference matrix of order $n$ exists only if $n - 1$ is a sum of two squares \cite{Belevitch1950}. Lumsden, Kotsireas and Bright decided existence of periodic Golay pairs at every length below $106$ \cite{LumsdenKotsireasBright2024}. A skew-symmetric quaternary conference matrix of order $k \equiv 2 \bmod 4$ needs $k - 1$ a sum of two squares (its Pfaffian lies in $\mathbb{Z}[i]$ and has norm $(k-1)^{k/2}$). Skew-type designs are ordered lexicographically in $(m, n)$; for $m = 1$, $n = 4t$, $t$ odd, they come from circulant G-matrices of order $t$ and need $n - 2$ a sum of two squares \cite{GeramitaSeberry}, and for $8 \mid n$ from skew Hadamard matrices of order $n/2$.}
\end{table}

\begin{proposition}\label{prop:sym-od}
Let $4 \mid n$. If there is a symmetric $\OD(n; 1, n-1)$, then every prime $p \equiv \pm 3 \bmod 8$ divides $n - 1$ to an even power when $8 \mid n$, and every prime $p \equiv 5, 7 \bmod 8$ divides $n - 1$ to an even power when $n \equiv 4 \bmod 8$.
\end{proposition}

\begin{proof}
Let $xP + yN$ be the design. Then $P$ is a symmetric signed permutation matrix and $N$ a symmetric $\{0, \pm 1\}$-matrix, each entry is non-zero in exactly one of them, and
\[
  P^2 = I, \qquad N^2 = (n-1)I, \qquad PN = -NP.
\]
Write $P_{a,\pi(a)} = \varepsilon_a$, where $\pi$ is an involution with $t$ transpositions and $\varepsilon_{\pi(a)} = \varepsilon_a$.

Since $N^{-1}PN = -P$, we have $\operatorname{tr} P = 0$, so $\pi$ has $g$ fixed points $a$ with $\varepsilon_a = 1$, $g$ with $\varepsilon_a = -1$, and $t = n/2 - g$. For fixed points $a \ne b$, the $(a, b)$ entry of $PN + NP = 0$ is $(\varepsilon_a + \varepsilon_b)N_{ab}$ with $N_{ab} \ne 0$, so $\varepsilon_a = -\varepsilon_b$; hence $g \le 1$, and $t \ge 1$ as $n \ge 4$. Let $\pi$ swap $i$ and $j$. The $(i, i)$ entry of $NPN = -PN^2 = -(n-1)P$ gives
\[
  0 = \sum_b \varepsilon_b N_{ib}N_{i,\pi(b)}.
\]
The fixed points $b$ contribute $\sum_b \varepsilon_b = \operatorname{tr} P = 0$; $b = i$ and $b = j$ contribute $0$, since $N_{ij} = 0$; and each of the other $t - 1$ transpositions $\{b, \pi(b)\}$ contributes $2\varepsilon_b N_{ib}N_{i,\pi(b)} = \pm 2$. Hence $t$ is odd.

The eigenspace of $P$ for $1$ has the orthogonal basis consisting of the $e_a$ with $\pi(a) = a$ and $\varepsilon_a = 1$, and one vector $e_a + \varepsilon_a e_{\pi(a)}$ for each transposition; that for $-1$ has the $e_a$ with $\pi(a) = a$ and $\varepsilon_a = -1$, and the vectors $e_a - \varepsilon_a e_{\pi(a)}$. Both have Gram matrix $\varphi = \langle 1 \rangle^{g} \oplus \langle 2 \rangle^{t}$, of dimension $k = n/2$ and discriminant $d = 2^t$. Since $PN = -NP$ and $N\T N = (n-1)I$, $N$ maps the first eigenspace onto the second and multiplies the form by $n - 1$, so $(n-1)\varphi$ and $\varphi$ are equivalent over $\mathbb{Q}$.

For a prime $\ell$, let $(a, b)_\ell$ be the Hilbert symbol and $s_\ell(\langle a_1, \dots, a_k \rangle) = \prod_{r < s} (a_r, a_s)_\ell$ the Hasse invariant, which depends only on the equivalence class of the form over $\mathbb{Q}$ \cite{GnilkeOCathainOlmezNunezPonasso2024}. As the symbol is bilinear and $(c, c)_\ell = (c, -1)_\ell$,
\[
  s_\ell(c\varphi) = s_\ell(\varphi)\,(c, -1)_\ell^{k(k-1)/2}\,(c, d)_\ell^{k-1}.
\]
With $c = n - 1$, $k$ even and $t$ odd, this gives $(n-1, 2)_\ell = 1$ for every $\ell$ when $8 \mid n$, and $(n-1, -2)_\ell = 1$ when $n \equiv 4 \bmod 8$. At an odd prime $p$ these symbols are $(2/p)^{\operatorname{ord}_p(n-1)}$ and $(-2/p)^{\operatorname{ord}_p(n-1)}$.
\end{proof}

The proposition excludes $n = 16$, $36$, $40$, $56$, $88$, $92$, $96$, \dots; the smallest order it allows at which no design is known is $64$.

Williamson matrices do not exist at orders $35$, $47$, $53$, $59$ \cite{Djokovic35, HolzmannKharaghaniTayfehRezaie} and $65$ \cite{Graham2026, Kumar2026, RussoVincent2026}, and Russo and Vincent report none at $67$ \cite{RussoVincent2026}; hence neither do propus difference families in $\Z_v$ with all blocks symmetric at these orders. An abelian group containing a skew Hadamard difference set, a $(v, (v-1)/2, (v-3)/4)$ difference set $D$ with $D \cap -D = \emptyset$, has prime power order, and Garcia extends this to nilpotent groups \cite{Garcia2026}. Valtonen classified symmetric Hadamard matrices up to equivalence for orders at most $32$, correcting the earlier classification at order $28$ \cite{Valtonen2026}.

%======================================================================
\FloatBarrier
\section{Open orders}\label{sec:tables}
%======================================================================

Tables~\ref{tab:open-skew} and~\ref{tab:open-symmetric} list the $100$ smallest open orders of each kind; the full list can be inferred from the Appendix. Each order is written as $n = mq$, where $q$ is the largest odd prime power that divides $n$ exactly; a row lists the values of $q$ for one $m$, with their number.

Kline noticed that symmetric Hadamard matrices of orders $2116 = 46^2$ and $4356 = 66^2$ follow from a theorem of Wallis and Whiteman \cite[Cor.~17]{WallisWhiteman1972}, that a symmetric conference matrix of order $p - 1$, $p$ a prime power, gives a symmetric Hadamard matrix of order $(p-1)^2$: with $p = 47$ and Mathon's matrix of order $46$ \cite{Mathon1978}, and with $p = 67$ and Gritsenko's matrix of order $66$ \cite{Gritsenko2021}, both published before the census \cite{Kline2026census}. Theorem~\ref{thm:sym-ky} gives the orders $4(q+2)$ with $q = 293, 317, 389, 461, 653, 677, 821, 941$. At these orders the tables of Zaitsev, Kharaghani, Mohammadian and Tayfeh-Rezaie list quaternary Hadamard matrices of order $2(q+2)$ \cite{Zaitsev2026}, without a claim of symmetry. For $q = 293$, $317$, $389$, $461$, $653$, $677$ these matrices are monomially equivalent to symmetric ones \cite{Kumar2026}, and a symmetric quaternary Hadamard matrix gives a real symmetric Hadamard matrix of twice the order.

Some published lists claim orders that we count as open. Table~5 of Cati and Pasechnik \cite{HadamardDatabase} implies skew Hadamard matrices of orders $4 \cdot 783$ and $4 \cdot 921$, and it and \cite[Table~9.2]{Seberry:Yamada:2020} give one of order $8 \cdot 823$; we found no construction of these, and the Hadamard matrix of order $8 \cdot 823$ of \cite[Cor.~39]{SeberryYamada1990} is not claimed to be skew. Table~9.4 of \cite{Seberry:Yamada:2020} claims symmetric Hadamard matrices of order $4v$ at $v = 107$, $163$, $275$, $347$, $397$, citing the uncorrected form of \cite[Cor.~1]{SeberryBalonin2017} discussed after Corollary~\ref{cor:q+2} and, for $v = 397$, a family that would need $793 = 13 \cdot 61$ to be a prime power.

% --- begin tables/tab_open_skew.tex ---
\begin{table}[htbp]
\centering\small
\caption{The 100 smallest open orders for skew Hadamard matrices.}
\label{tab:open-skew}
\begin{tabular}{lr>{\raggedright\arraybackslash}p{12.8cm}}
\toprule
$n$ & \# & $q$ \\
\midrule
$4\,q$ & 48 & 101, 107, 149, 167, 179, 191, 193, 223, 229, 233, 257, 269, 277, 283, $17^2$, 311, 317, 337, 347, 349, 359, $19^2$, 373, 389, 401, 409, 419, 433, 443, 449, 457, 461, 479, 487, 491, 509, 523, $23^2$, 541, 557, 569, 571, 577, 599, $5^4$, 641, 643, 647 \\
$4\cdot 3\,q$ & 9 & 59, 67, 101, 163, 179, 181, 191, 193, 199 \\
$4\cdot 5\,q$ & 11 & 47, 53, 59, 61, 67, 89, 97, 101, 103, 113, $11^2$ \\
$4\cdot 7\,q$ & 4 & 47, 59, 83, 89 \\
$4\cdot 9\,q$ & 3 & 17, $5^2$, 61 \\
$4\cdot 11\,q$ & 2 & 47, 53 \\
$4\cdot 13\,q$ & 5 & 23, $5^2$, 37, 47, $7^2$ \\
$4\cdot 15\,q$ & 1 & 29 \\
$4\cdot 17\,q$ & 4 & $3^3$, 29, 31, 37 \\
$4\cdot 19\,q$ & 1 & 31 \\
$4\cdot 33\,q$ & 1 & 19 \\
$4\cdot 35\,q$ & 2 & 13, 17 \\
$8\,q$ & 9 & 149, 167, 179, 233, 257, 269, 283, 311, 317 \\
\midrule
 & 100 & \\
\bottomrule
\end{tabular}
\end{table}
% --- end tables/tab_open_skew.tex ---
% --- begin tables/tab_open_symmetric.tex ---
\begin{table}[htbp]
\centering\small
\caption{The 100 smallest open orders for symmetric Hadamard matrices.}
\label{tab:open-symmetric}
\begin{tabular}{lr>{\raggedright\arraybackslash}p{12.8cm}}
\toprule
$n$ & \# & $q$ \\
\midrule
$4\,q$ & 34 & 107, 163, 167, 179, 223, 239, 251, 269, 277, 283, 311, 317, $7^3$, 347, 349, 359, 373, 397, 419, 443, 461, 479, 487, 491, 509, 523, 541, 557, 571, 599, 631, 643, 647, 653 \\
$4\cdot 3\,q$ & 6 & 71, 83, 101, 173, 179, 191 \\
$4\cdot 5\,q$ & 7 & $7^2$, 61, 67, 89, 97, 103, $11^2$ \\
$4\cdot 7\,q$ & 7 & 17, 41, 47, 59, 79, 83, 89 \\
$4\cdot 9\,q$ & 2 & 41, 73 \\
$4\cdot 11\,q$ & 6 & 19, 23, $5^2$, 31, $7^2$, 53 \\
$4\cdot 13\,q$ & 5 & 23, 29, 31, 47, $7^2$ \\
$4\cdot 15\,q$ & 1 & 23 \\
$4\cdot 17\,q$ & 3 & 29, 31, 37 \\
$4\cdot 19\,q$ & 3 & $5^2$, $3^3$, 31 \\
$4\cdot 23\,q$ & 2 & $5^2$, $3^3$ \\
$4\cdot 35\,q$ & 2 & 13, 17 \\
$8\,q$ & 10 & 107, 167, 179, 239, 251, 269, 277, 283, 311, 317 \\
$8\cdot 3\,q$ & 2 & 71, 83 \\
$8\cdot 5\,q$ & 2 & $7^2$, 61 \\
$8\cdot 7\,q$ & 3 & 17, 41, 47 \\
$8\cdot 11\,q$ & 3 & 19, 23, $5^2$ \\
$8\cdot 13\,q$ & 1 & 23 \\
$16\,q$ & 1 & 107 \\
\midrule
 & 100 & \\
\bottomrule
\end{tabular}
\end{table}
% --- end tables/tab_open_symmetric.tex ---

%======================================================================
\section{Open problems}\label{sec:problems}
%======================================================================

\begin{problem}[Existence]\label{prob:skew}
Is there a skew Hadamard matrix, and a symmetric Hadamard matrix, at every order divisible by $4$?
\end{problem}

\begin{problem}[Asymptotic existence]\label{prob:asymptotic}
For every odd $v$, is there a $t$ such that a skew Hadamard matrix of order $2^t v$ exists? The conjecture is due to Seberry \cite{SeberrySkew1978}. Since $2^{t} \cdot 509203 - 1$ is never a prime power \cite[Thm.~13]{HadamardDatabase}, Paley matrices alone do not suffice.
\end{problem}

Kline constructed skew Hadamard matrices of order $2^{38} \cdot 509203$, and of order $2^tv$ with $t$ explicit for every prime power $v \equiv 3, 5 \bmod 8$ and $v \equiv 7 \bmod 16$, by substituting blocks from the field of order $v$ into orthogonal designs of order a power of $2$, following Seberry \cite{Kline2026expbounds, SeberrySkew1978}. For symmetric matrices the answer is yes.

\begin{theorem}[Kolpakov {\cite[Lemma~8]{Kolpakov2026short}}]\label{thm:kolpakov}
Let $v > 1$ be odd, and let $u_i$, $w_i$ be $\{\pm 1\}$-sequences of length $a_i$, $1 \le i \le r$, with $a_1 + \dots + a_r = (v-1)/2$, whose aperiodic autocorrelations sum to $0$ at every non-zero shift. Then there is a symmetric Hadamard matrix of order $2^tv$ for every $t \ge 8r + 9$.
\end{theorem}

Golay pairs exist at every length $2^a10^b26^c$ \cite{Golay1961, Turyn1974}. Taking lengths $2^j$ from the binary expansion of $(v-1)/2$ gives a symmetric Hadamard matrix of order $2^tv$ for every odd $v$, with $t \le 8\log_2 v + 9$; Kolpakov claims $t \le 2^{O(3^{\log^* v})}$ \cite[Cor.~7]{Kolpakov2026short}.

\begin{problem}[Symmetric matrices of order $4q$]\label{prob:sym-5mod8}
Is there a symmetric Hadamard matrix of order $4q$ for every prime power $q \equiv 5 \bmod 8$? For $54$ prime powers $q \equiv 5 \bmod 8$ with $4q \le 10\,000$ the order $4q$ is open, the smallest being $q = 269$.
\end{problem}

\begin{problem}[Symmetric matrices of order $3(q+1)$]\label{prob:sym-3q}
Is there a symmetric Hadamard matrix of order $3(q+1)$ for every prime power $q \equiv 3 \bmod 8$? For $30$ prime powers $q \equiv 3 \bmod 8$ with $3(q+1) \le 10\,000$ the order $3(q+1)$ is open for symmetric matrices, the smallest being $852 = 3(283 + 1)$.
\end{problem}

Skew ones exist by Theorem~\ref{thm:skew-3q}.

\begin{problem}[Amicable Hadamard matrices]\label{prob:amicable}
Is there a pair of amicable Hadamard matrices at every order divisible by $4$?
\end{problem}

\begin{problem}[Good matrices]\label{prob:good}
Do circulant good matrices exist at infinitely many orders?
\end{problem}

\section*{Statement of AI Use}

\'O Cath\'ain used Anthropic's Claude (Claude Opus 5.5, via Claude Code, November and December 2026) extensively in this work. Claude wrote the Python programs that rebuilt and checked the matrices of Appendix~\ref{sec:grid}, computed and checked the values in Table~\ref{tab:grid}, and computed the counts of Tables~\ref{tab:skew} and~\ref{tab:symmetric}. Sections of the paper were drafted using Claude, then checked and rewritten by hand. Kumar's results \cite{Kumar2026paper} were obtained with Generalised Superintelligence's Discovery Engine, a model-agnostic research system, which for this work ran Anthropic's Claude Opus 5.5 and OpenAI's GPT-6 Astra (October--November 2026); every matrix in \cite{Kumar2026paper} was verified by exact computation from its certificate. The authors take full responsibility for all claims made in this paper.

\bibliographystyle{abbrv}
\bibliography{Biblio}

\def\Dbar{\leavevmode\lower.6ex\hbox to 0pt{\hskip-.23ex \accent"16\hss}D}
\begin{thebibliography}{100}

\bibitem{AbuzinBaloninDjokovicKotsireas2019}
L.~V. Abuzin, N.~A. Balonin, D.~{\v{Z}}. \DJ{o}kovi\'c, and I.~S. Kotsireas.
\newblock Hadamard matrices from {G}oethals--{S}eidel difference families with
  a repeated block.
\newblock {\em Inf. Control Syst., no.~5}, pages 2--9, 2019.

\bibitem{BaloninDjokovic2018}
N.~A. Balonin and D.~{\v{Z}}. \DJ{o}kovi\'c.
\newblock Symmetric {H}adamard matrices of orders 268, 412, 436 and 604.
\newblock {\em Inf. Control Syst., no.~4}, pages 2--8, 2018.

\bibitem{BaloninDjokovicKarbovskiy2018}
N.~A. Balonin, D.~{\v{Z}}. \DJ{o}kovi\'c, and D.~A. Karbovskiy.
\newblock Construction of symmetric {H}adamard matrices of order $4v$ for
  $v=47,73,113$.
\newblock {\em Spec. Matrices}, 6:11--22, 2018.

\bibitem{Belevitch1950}
V.~Belevitch.
\newblock Theory of $2n$-terminal networks with applications to conference
  telephony.
\newblock {\em Electr. Commun.}, 27(3):231--244, 1950.

\bibitem{Belevitch1968}
V.~Belevitch.
\newblock Conference networks and {H}adamard matrices.
\newblock {\em Ann. Soc. Sci. Bruxelles S\'er. I}, 82:13--32, 1968.

\bibitem{BrightDjokovicKotsireasGanesh2019}
C.~Bright, D.~{\v{Z}}. \DJ{o}kovi\'c, I.~Kotsireas, and V.~Ganesh.
\newblock A {SAT}+{CAS} approach to finding good matrices: new examples and
  counterexamples.
\newblock In {\em Proceedings of the AAAI Conference on Artificial
  Intelligence}, volume~33, pages 1435--1442, 2019.

\bibitem{BrouwerSRGtables}
A.~E. Brouwer.
\newblock Parameters of strongly regular graphs.
\newblock \url{https://aeb.win.tue.nl/graphs/srg/srgtab.html}.

\bibitem{HadamardDatabase}
M.~Cati and D.~V. Pasechnik.
\newblock A database of constructions of {H}adamard matrices, 2024.
\newblock arXiv:2411.18897.

\bibitem{DelsarteGoethalsSeidel1971}
P.~Delsarte, J.-M. Goethals, and J.~J. Seidel.
\newblock Orthogonal matrices with zero diagonal {II}.
\newblock {\em Canad. J. Math.}, 23:816--832, 1971.

\bibitem{DiMatteoDjokovicKotsireas2015}
O.~Di~Matteo, D.~{\v{Z}}. \DJ{o}kovi\'c, and I.~S. Kotsireas.
\newblock Symmetric {H}adamard matrices of order 116 and 172 exist.
\newblock {\em Spec. Matrices}, 3:227--234, 2015.

\bibitem{Djokovic1992a}
D.~{\v{Z}}. \DJ{o}kovi\'c.
\newblock Construction of some new {H}adamard matrices.
\newblock {\em Bull. Austral. Math. Soc.}, 45:327--332, 1992.

\bibitem{Djokovic1992b}
D.~{\v{Z}}. \DJ{o}kovi\'c.
\newblock Skew {H}adamard matrices of order $4\cdot 37$ and $4\cdot 43$.
\newblock {\em J. Combin. Theory Ser. A}, 61:319--321, 1992.

\bibitem{Djokovic1992c}
D.~{\v{Z}}. \DJ{o}kovi\'c.
\newblock Ten new orders for {H}adamard matrices of skew type.
\newblock {\em Univ. Beograd. Publ. Elektrotehn. Fak. Ser. Mat.}, 3:47--59,
  1992.

\bibitem{Djokovic1993good}
D.~{\v{Z}}. \DJ{o}kovi\'c.
\newblock Good matrices of orders 33, 35 and 127 exist.
\newblock {\em J. Combin. Math. Combin. Comput.}, 14:145--152, 1993.

\bibitem{Djokovic35}
D.~{\v{Z}}. \DJ{o}kovi\'c.
\newblock Williamson matrices of order $4n$ for $n=33,35,39$.
\newblock {\em Discrete Math.}, 115:267--271, 1993.

\bibitem{Djokovic1994}
D.~{\v{Z}}. \DJ{o}kovi\'c.
\newblock Five new orders for {H}adamard matrices of skew type.
\newblock {\em Australas. J. Combin.}, 10:259--264, 1994.

\bibitem{Djokovic188}
D.~{\v{Z}}. \DJ{o}kovi\'c.
\newblock Skew-{H}adamard matrices of orders 188 and 388 exist.
\newblock {\em Int. Math. Forum}, 3(22):1063--1068, 2008.

\bibitem{Djokovic436}
D.~{\v{Z}}. \DJ{o}kovi\'c.
\newblock Skew-{H}adamard matrices of orders 436, 580 and 988 exist.
\newblock {\em J. Combin. Des.}, 16(6):493--498, 2008.

\bibitem{Djokovic2011pgp}
D.~{\v{Z}}. \DJ{o}kovi\'c.
\newblock Cyclic $(v; r, s; \lambda)$ difference families with two base blocks
  and $v \le 50$.
\newblock {\em Ann. Comb.}, 15:233--254, 2011.

\bibitem{Djokovic2022}
D.~{\v{Z}}. \DJ{o}kovi\'c.
\newblock Some new symmetric {H}adamard matrices.
\newblock {\em Inf. Control Syst., no.~2}, pages 2--10, 2022.
\newblock arXiv:2101.05429.

\bibitem{Djokovic2023skew}
D.~{\v{Z}}. \DJ{o}kovi\'c.
\newblock Hadamard matrices: skew of orders 276, 292 and symmetric 372, 2023.
\newblock arXiv:2301.02751.

\bibitem{Djokovic2024}
D.~{\v{Z}}. \DJ{o}kovi\'c.
\newblock Two classes of {H}adamard matrices of {G}oethals--{S}eidel type,
  2024.
\newblock arXiv:2404.14375.

\bibitem{Djokovic2025}
D.~{\v{Z}}. \DJ{o}kovi\'c.
\newblock Orthogonal designs and symmetric {H}adamard matrices, 2025.
\newblock arXiv:2508.17141.

\bibitem{DjokovicGolubitskyKotsireas}
D.~{\v{Z}}. \DJ{o}kovi\'c, O.~Golubitsky, and I.~S. Kotsireas.
\newblock Some new orders of {H}adamard and skew-{H}adamard matrices.
\newblock {\em J. Combin. Des.}, 22(6):270--277, 2014.

\bibitem{DjokovicKotsireasPGP2015}
D.~{\v{Z}}. \DJ{o}kovi{\'c} and I.~S. Kotsireas.
\newblock Some new periodic {G}olay pairs.
\newblock {\em Numer. Algorithms}, 69(3):523--530, 2015.

\bibitem{DjokovicKotsireas2016}
D.~{\v{Z}}. \DJ{o}kovi\'c and I.~S. Kotsireas.
\newblock A class of cyclic $(v;k_1,k_2,k_3;\lambda)$ difference families with
  $v\equiv 3\bmod 4$ a prime.
\newblock {\em Spec. Matrices}, 4:317--325, 2016.

\bibitem{DjokovicKotsireas2018GS}
D.~{\v{Z}}. \DJ{o}kovi\'c and I.~S. Kotsireas.
\newblock {G}oethals--{S}eidel difference families with symmetric or skew base
  blocks.
\newblock {\em Math. Comput. Sci.}, 12:373--388, 2018.

\bibitem{DjokovicSeberryCensus}
D.~{\v{Z}}. \DJ{o}kovi\'c and J.~Seberry.
\newblock Census of symmetric and skew {H}adamard matrices of order $4v$ for
  odd $v<2500$, 2025.
\newblock HADAMARD 2025, Seville,
  \url{https://us.ticmeet.com/assets/archivos/d6f1d9b8-d39f-4888-925a-7eb81c4905cc/jenni-paper.pdf}.

\bibitem{EganKotsireasLondonOCathain2026}
R.~Egan, I.~S. Kotsireas, S.~London, and P.~\'O~Cath\'ain.
\newblock Recent progress in the construction of {H}adamard matrices, 2026.
\newblock arXiv:2610.27175.

\bibitem{FletcherKoukouvinosSeberry2004}
R.~J. Fletcher, C.~Koukouvinos, and J.~Seberry.
\newblock New skew-{H}adamard matrices of order $4\cdot 59$ and new {D}-optimal
  designs of order $2\cdot 59$.
\newblock {\em Discrete Math.}, 286:251--253, 2004.

\bibitem{Garcia2026}
V.~A. Garcia.
\newblock On the non-existence of skew-{H}adamard difference sets in certain
  non-abelian groups, 2026.
\newblock arXiv:2606.13536.

\bibitem{GeorgiouKoukouvinos2002G}
S.~Georgiou and C.~Koukouvinos.
\newblock On circulant {$G$}-matrices.
\newblock {\em J. Combin. Math. Combin. Comput.}, 40:205--225, 2002.

\bibitem{GeorgiouKoukouvinosStylianou2002}
S.~Georgiou, C.~Koukouvinos, and S.~Stylianou.
\newblock On good matrices, skew {H}adamard matrices and optimal designs.
\newblock {\em Comput. Statist. Data Anal.}, 41:171--184, 2002.

\bibitem{GeramitaSeberry}
A.~V. Geramita and J.~Seberry.
\newblock {\em Orthogonal Designs: Quadratic Forms and {H}adamard Matrices}.
\newblock Marcel Dekker, New York, 1979.

\bibitem{GnilkeOCathainOlmezNunezPonasso2024}
O.~W. Gnilke, P.~{\'O}~Cath{\'a}in, O.~Olmez, and G.~Nu{\~n}ez~Ponasso.
\newblock Invariants of quadratic forms and applications in design theory.
\newblock {\em Linear Algebra Appl.}, 682:1--27, 2024.

\bibitem{GoethalsSeidel1967}
J.-M. Goethals and J.~J. Seidel.
\newblock Orthogonal matrices with zero diagonal.
\newblock {\em Canad. J. Math.}, 19:1001--1010, 1967.

\bibitem{GoethalsSeidel1970}
J.-M. Goethals and J.~J. Seidel.
\newblock A skew {H}adamard matrix of order 36.
\newblock {\em J. Austral. Math. Soc.}, 11:343--344, 1970.

\bibitem{Golay1961}
M.~J.~E. Golay.
\newblock Complementary series.
\newblock {\em IRE Trans. Inform. Theory}, IT-7:82--87, 1961.

\bibitem{Graham2026}
P.~Graham.
\newblock Nonexistence of {W}illiamson matrices of order 65, 2026.
\newblock Zenodo, \url{https://doi.org/10.5281/zenodo.23584886}.

\bibitem{Gritsenko2021}
O.~Gritsenko.
\newblock On strongly regular graph with parameters $(65; 32; 15; 16)$, 2021.
\newblock arXiv:2102.05432.

\bibitem{HolzmannKharaghaniTayfehRezaie}
W.~H. Holzmann, H.~Kharaghani, and B.~Tayfeh-Rezaie.
\newblock Williamson matrices up to order 59.
\newblock {\em Des. Codes Cryptogr.}, 46(3):343--352, 2008.

\bibitem{Hunt1972}
D.~C. Hunt.
\newblock Skew-{H}adamard matrices of order less than 100.
\newblock In J.~Wallis and W.~D. Wallis, editors, {\em Proceedings of the First
  Australian Conference on Combinatorial Mathematics (Newcastle, 1972)}, pages
  23--27. TUNRA, Newcastle, NSW, 1972.

\bibitem{JedwabPender2025}
J.~Jedwab and T.~Pender.
\newblock Two constructions of quaternary {L}egendre pairs of even length.
\newblock {\em Comb. Theory}, 5(2), 2025.
\newblock Paper No.~15.

\bibitem{Kline2026expbounds}
J.~Kline.
\newblock Explicit exponent bounds for skew {H}adamard matrices with
  prime-power odd part, 2026.
\newblock Zenodo, \url{https://doi.org/10.5281/zenodo.24814637}.

\bibitem{Kline2026oddpowers}
J.~Kline.
\newblock Odd powers of skew-symmetric quaternary conference matrices, 2026.
\newblock Zenodo, \url{https://doi.org/10.5281/zenodo.24759475}.

\bibitem{Kline2026twofield}
J.~Kline.
\newblock Real skew {H}adamard matrices from quaternary conference matrices,
  2026.
\newblock Zenodo, \url{https://doi.org/10.5281/zenodo.24750060}.

\bibitem{Kline2026quartics}
J.~Kline.
\newblock Skew {H}adamard matrices of orders 4040, 5192, 5960 and 6216, 2026.
\newblock Zenodo, \url{https://doi.org/10.5281/zenodo.24357696}.

\bibitem{Kline2026skew146}
J.~Kline.
\newblock Skew {H}adamard matrices of orders 6424 and 9928, 2026.
\newblock Zenodo, \url{https://doi.org/10.5281/zenodo.24765370}.

\bibitem{Kline2026skew}
J.~Kline.
\newblock A skew {H}adamard matrix of order 2120, 2026.
\newblock Zenodo, \url{https://doi.org/10.5281/zenodo.24356140}.

\bibitem{Kline2026}
J.~Kline.
\newblock A symmetric {H}adamard matrix of order 8740, 2026.
\newblock Zenodo, \url{https://doi.org/10.5281/zenodo.24383049}.

\bibitem{Kline2026census}
J.~Kline.
\newblock An update to the census: symmetric {H}adamard matrices of orders 2116
  and 4356, 2026.
\newblock Zenodo, \url{https://doi.org/10.5281/zenodo.24382706}.

\bibitem{Kolpakov2026short}
A.~Kolpakov.
\newblock Hadamard orders in short intervals, 2026.
\newblock Preprint, \url{https://hexagonmath.org/2612.00445}.

\bibitem{KotsireasKoukouvinos2008}
I.~S. Kotsireas and C.~Koukouvinos.
\newblock New skew-{H}adamard matrices via computational algebra.
\newblock {\em Australas. J. Combin.}, 41:235--248, 2008.

\bibitem{KotsireasKoukouvinos2008pgp}
I.~S. Kotsireas and C.~Koukouvinos.
\newblock Periodic complementary binary sequences of length 50.
\newblock {\em Int. J. Appl. Math.}, 21:509--514, 2008.

\bibitem{KotsireasKoutschanWinterhof2025}
I.~S. Kotsireas, C.~Koutschan, and A.~Winterhof.
\newblock Quaternary {L}egendre pairs {II}.
\newblock {\em Discrete Math.}, 348(9), 2025.
\newblock Paper No.~114501.

\bibitem{KotsireasWinterhof2024}
I.~S. Kotsireas and A.~Winterhof.
\newblock Quaternary {L}egendre pairs.
\newblock In C.~J. Colbourn and J.~H. Dinitz, editors, {\em New Advances in
  Designs, Codes and Cryptography}, volume~86 of {\em Fields Inst. Commun.},
  pages 289--304. Springer, Cham, 2024.

\bibitem{KoukouvinosSeberryG1993}
C.~Koukouvinos and J.~Seberry.
\newblock On {$G$}-matrices.
\newblock {\em Bull. Inst. Combin. Appl.}, 9:40--44, 1993.

\bibitem{KoukouvinosSkew}
C.~Koukouvinos and S.~Stylianou.
\newblock On skew-{H}adamard matrices.
\newblock {\em Discrete Math.}, 308(13):2723--2731, 2008.

\bibitem{Kumar2026paper}
K.~Kumar.
\newblock New families and orders of skew-{H}adamard and symmetric {H}adamard
  matrices, 2026.
\newblock Manuscript, \url{https://github.com/vatskishan03/Hadamard}.

\bibitem{Kumar2026}
K.~Kumar.
\newblock New {H}adamard matrices.
\newblock \url{https://github.com/vatskishan03/Hadamard}, 2026.

\bibitem{Lebedev2026}
N.~Lebedev.
\newblock Quaternary {L}egendre pairs of lengths 42, 46, 52, 58, 66, 72, and
  80, 2026.
\newblock arXiv:2609.04589.

\bibitem{LumsdenKotsireasBright2024}
T.~Lumsden, I.~S. Kotsireas, and C.~Bright.
\newblock New results on periodic {G}olay pairs, 2024.
\newblock arXiv:2408.15611.

\bibitem{Mathon1978}
R.~Mathon.
\newblock Symmetric conference matrices of order $pq^2+1$.
\newblock {\em Canad. J. Math.}, 30(2):321--331, 1978.

\bibitem{Miyamoto1991}
M.~Miyamoto.
\newblock A construction of {H}adamard matrices.
\newblock {\em J. Combin. Theory Ser. A}, 57(1):86--108, 1991.

\bibitem{MomiharaXiang2018}
K.~Momihara and Q.~Xiang.
\newblock Constructions of skew {H}adamard difference families.
\newblock {\em European J. Combin.}, 76:73--81, 2019.

\bibitem{MuzychukXiang}
M.~Muzychuk and Q.~Xiang.
\newblock Symmetric {B}ush-type {H}adamard matrices of order {$4m^4$} exist for
  all odd {$m$}.
\newblock {\em Proc. Amer. Math. Soc.}, 134(8):2197--2204, 2006.

\bibitem{Paley1933}
R.~Paley.
\newblock On orthogonal matrices.
\newblock {\em J. Math. Phys.}, 12:311--320, 1933.

\bibitem{Pender2020}
T.~Pender.
\newblock Balanced group matrices: Theory and applications.
\newblock Thesis, University of Lethbridge, 2020.

\bibitem{Raghavarao1960}
D.~Raghavarao.
\newblock Some aspects of weighing designs.
\newblock {\em Ann. Math. Statist.}, 31:878--884, 1960.

\bibitem{RobinsonSeberry1978}
P.~J. Robinson and J.~Seberry.
\newblock On the structure and existence of some amicable orthogonal designs.
\newblock {\em J. Austral. Math. Soc. Ser. A}, 25:118--128, 1978.

\bibitem{RussoVincent2026}
V.~Russo and T.~Vincent.
\newblock Hunting {H}adamards, 2026.
\newblock \url{https://hadamards.com}.

\bibitem{Schumer2026}
A.~Schumer.
\newblock Periodic {$T$}-matrices of order 151 and a skew spin
  {G}oethals--{S}eidel family over {$\mathbb{Z}/919\mathbb{Z}$}: certificates
  and {H}adamard constructions of orders 3676, 5436, 6644, and 7852.
\newblock Zenodo, \url{https://doi.org/10.5281/zenodo.22820997}, 2026.

\bibitem{SeberrySkew1978}
J.~Seberry.
\newblock On skew {H}adamard matrices.
\newblock {\em Ars Combin.}, 6:255--275, 1978.

\bibitem{SeberrySkew}
J.~Seberry.
\newblock Some infinite classes of {H}adamard matrices.
\newblock {\em J. Austral. Math. Soc. Ser. A}, 29(2):235--242, 1980.

\bibitem{Seberry2017OD}
J.~Seberry.
\newblock {\em Orthogonal Designs: Hadamard Matrices, Quadratic Forms and
  Algebras}.
\newblock Springer, 2017.

\bibitem{SeberryBalonin2017}
J.~Seberry and N.~A. Balonin.
\newblock Two infinite families of symmetric {H}adamard matrices.
\newblock {\em Australas. J. Combin.}, 69(3):349--357, 2017.

\bibitem{SeberryWhiteman1988}
J.~Seberry and A.~L. Whiteman.
\newblock New {H}adamard matrices and conference matrices obtained via
  {M}athon's construction.
\newblock {\em Graphs Combin.}, 4:355--377, 1988.

\bibitem{SeberryYamada1990}
J.~Seberry and M.~Yamada.
\newblock On the products of {H}adamard matrices, {W}illiamson matrices and
  other orthogonal matrices using {$M$}-structures.
\newblock {\em J. Combin. Math. Combin. Comput.}, 7:97--137, 1990.

\bibitem{Seberry:Yamada:2020}
J.~Seberry and M.~Yamada.
\newblock {\em Hadamard matrices--constructions using number theory and
  algebra}.
\newblock John Wiley \& Sons, Inc., Hoboken, NJ, 2020.

\bibitem{Spence1975b}
E.~Spence.
\newblock Skew-{H}adamard matrices of the {G}oethals--{S}eidel type.
\newblock {\em Canadian J. Math.}, 27(3):555--560, 1975.

\bibitem{Spence1977b}
E.~Spence.
\newblock An infinite family of {W}illiamson matrices.
\newblock {\em J. Austral. Math. Soc. Ser. A}, 24:252--256, 1977.

\bibitem{Szekeres1969}
G.~Szekeres.
\newblock Tournaments and {H}adamard matrices.
\newblock {\em Enseign. Math.}, 15:269--278, 1969.

\bibitem{Szekeres1971}
G.~Szekeres.
\newblock Cyclotomy and complementary difference sets.
\newblock {\em Acta Arith.}, 18:349--353, 1971.

\bibitem{Szekeres1988}
G.~Szekeres.
\newblock A note on skew type orthogonal $\pm1$ matrices.
\newblock In {\em Combinatorics ({E}ger, 1987)}, volume~52 of {\em Colloq.
  Math. Soc. J\'anos Bolyai}, pages 489--498. North-Holland, Amsterdam, 1988.

\bibitem{Turyn1971}
R.~J. Turyn.
\newblock On {$C$}-matrices of arbitrary powers.
\newblock {\em Canad. J. Math.}, 23:531--535, 1971.

\bibitem{Turyn1972}
R.~J. Turyn.
\newblock An infinite class of {W}illiamson matrices.
\newblock {\em J. Combin. Theory Ser. A}, 12:319--321, 1972.

\bibitem{Turyn1974}
R.~J. Turyn.
\newblock Hadamard matrices, {B}aumert--{H}all units, four-symbol sequences,
  pulse compression, and surface wave encodings.
\newblock {\em J. Combin. Theory Ser. A}, 16:313--333, 1974.

\bibitem{Turyn1984}
R.~J. Turyn.
\newblock A special class of {W}illiamson matrices and difference sets.
\newblock {\em J. Combin. Theory Ser. A}, 36:111--115, 1984.

\bibitem{Valtonen2026}
T.~Valtonen.
\newblock Classification of symmetric {H}adamard matrices up to order 32, 2026.
\newblock arXiv:2608.06920.

\bibitem{Verma2026lp}
H.~Verma.
\newblock A quaternary {L}egendre pair of length 64, 2026.
\newblock arXiv:2609.25573.

\bibitem{Verma2026}
H.~Verma.
\newblock A symmetric conference matrix of order 86, 2026.
\newblock arXiv:2610.08893.

\bibitem{Wallis1970config}
J.~Wallis.
\newblock $(v, k, \lambda)$-configurations and {H}adamard matrices.
\newblock {\em J. Austral. Math. Soc.}, 11:297--309, 1970.

\bibitem{WallisAmicable1971}
J.~Wallis.
\newblock Amicable {H}adamard matrices.
\newblock {\em J. Combin. Theory Ser. A}, 11:296--298, 1971.

\bibitem{Wallis1971skew92}
J.~Wallis.
\newblock A skew-{H}adamard matrix of order 92.
\newblock {\em Bull. Austral. Math. Soc.}, 5:203--204, 1971.

\bibitem{WallisWhiteman1972}
J.~Wallis and A.~L. Whiteman.
\newblock Some classes of {H}adamard matrices with constant diagonal.
\newblock {\em Bull. Austral. Math. Soc.}, 7:233--249, 1972.

\bibitem{SeberryAsymptotic}
J.~S. Wallis.
\newblock On the existence of {H}adamard matrices.
\newblock {\em J. Combinatorial Theory Ser. A}, 21(2):188--195, 1976.

\bibitem{WallisStreetWallis1972}
W.~D. Wallis, A.~P. Street, and J.~S. Wallis.
\newblock {\em Combinatorics: {R}oom squares, sum-free sets, {H}adamard
  matrices}.
\newblock Lecture Notes in Mathematics, Vol. 292. Springer-Verlag, Berlin-New
  York, 1972.

\bibitem{Whiteman1971}
A.~L. Whiteman.
\newblock An infinite family of skew {H}adamard matrices.
\newblock {\em Pacific J. Math.}, 38:817--822, 1971.

\bibitem{Williamson1944}
J.~Williamson.
\newblock Hadamard's determinant theorem and the sum of four squares.
\newblock {\em Duke Math. J.}, 11:65--81, 1944.

\bibitem{Williamson1947}
J.~Williamson.
\newblock Note on {H}adamard's determinant theorem.
\newblock {\em Bull. Amer. Math. Soc.}, 53:608--613, 1947.

\bibitem{XiaXiaSeberryWu2005}
M.~Xia, T.~Xia, J.~Seberry, and J.~Wu.
\newblock An infinite family of {G}oethals--{S}eidel arrays.
\newblock {\em Discrete Appl. Math.}, 145:498--504, 2005.

\bibitem{Yamada1989}
M.~Yamada.
\newblock Some new series of {H}adamard matrices.
\newblock {\em J. Austral. Math. Soc. Ser. A}, 46(3):371--383, 1989.

\bibitem{Yamada1991}
M.~Yamada.
\newblock Hadamard matrices of generalized quaternion type.
\newblock {\em Discrete Math.}, 87(2):187--196, 1991.

\bibitem{Zaitsev2026}
V.~Zaitsev, H.~Kharaghani, A.~Mohammadian, and B.~Tayfeh-Rezaie.
\newblock Quaternary {H}adamard matrices.
\newblock \url{https://www.cs.uleth.ca/~zaitsevv/quaternary.html}, 2026.

\end{thebibliography}

\clearpage
\appendix
\section{Sources}\label{sec:grid}\label{sec:new}

Table~\ref{tab:grid} assigns one source to each order $4v$ of the census, $v < 2500$ odd, in column sk for skew and sy for symmetric matrices, with the codes of Tables~\ref{tab:skew} and~\ref{tab:symmetric}; other sources may also apply. Where no matrix of order $4v$ is known, the entry is the least $t$ for which one of order $2^tv \le 10\,000$ is known, so that the open orders are the $2^sv \le 10\,000$ with $2 \le s < t$. If there is none, the entry, in italics, is the least $t$ with $2^tv - 1$ a prime power, from Paley's matrices (Theorems~\ref{thm:paley} and~\ref{thm:amicable-paley}), or if smaller, in column sk Kline's exponent \cite{Kline2026expbounds} and in column sy $8r + 9$, $r$ the least number of integers $2^a10^b26^c$ summing to $(v-1)/2$ (Theorem~\ref{thm:kolpakov}); $\cdot$ marks the skew entries at $v = 1103$, $2489$, with neither for $t \le 1000$. Table~\ref{tab:new} lists the orders settled since the census, one construction per row; of the orders $2^tv$ with $t \ge 3$ it lists only the least, and only when $4v$ is open, since the others follow by doubling.

% --- begin tables/tab_grid.tex ---
\begingroup\footnotesize\setlength{\tabcolsep}{4pt}\renewcommand{\arraystretch}{1.1}\setlength{\LTcapwidth}{\textwidth}
\begin{longtable}{|*{5}{rcc|}}
\caption{One source for each order $4v$, $v < 2500$ odd.}\label{tab:grid}\\
\hline $v$ & sk & sy & $v$ & sk & sy & $v$ & sk & sy & $v$ & sk & sy & $v$ & sk & sy\\\hline\hline\endfirsthead
\hline $v$ & sk & sy & $v$ & sk & sy & $v$ & sk & sy & $v$ & sk & sy & $v$ & sk & sy\\\hline\hline\endhead
\endfoot
1 & P & P & 3 & P & T & 5 & P & T & 7 & P & T & 9 & G & T\\ \hline
11 & P & P & 13 & G & T & 15 & P & T & 17 & P & P & 19 & Z & T\\ \hline
21 & P & T & 23 & G & M & 25 & G & T & 27 & P & T & 29 & G & L\\ \hline
31 & Z & T & 33 & P & P & 35 & P & P & 37 & D & T & 39 & D & U\\ \hline
41 & P & T & 43 & D & L & 45 & P & T & 47 & D & L & 49 & D & T\\ \hline
51 & Z & T & 53 & P & P & 55 & Z & T & 57 & P & T & 59 & D & L\\ \hline
61 & P & T & 63 & P & T & 65 & D & E & 67 & D & L & 69 & D & T\\ \hline
71 & P & P & 73 & D & L & 75 & Z & T & 77 & P & P & 79 & Z & T\\ \hline
81 & D & Y & 83 & P & P & 85 & C & T & 87 & P & T & 89 & R & A\\ \hline
91 & Z & T & 93 & D & L & 95 & P & P & 97 & D & T & 99 & Z & T\\ \hline
101 & 3 & C & 103 & D & L & 105 & P & P & 107 & 3 & \textit{10} & 109 & D & L\\ \hline
111 & P & P & 113 & D & L & 115 & Z & T & 117 & P & T & 119 & A & 4\\ \hline
121 & D & T & 123 & P & P & 125 & P & P & 127 & D & L & 129 & D & T\\ \hline
131 & P & P & 133 & D & E & 135 & Z & T & 137 & P & P & 139 & Z & T\\ \hline
141 & P & T & 143 & P & P & 145 & D & T & 147 & P & T & 149 & 4 & C\\ \hline
151 & D & L & 153 & 3 & S & 155 & P & P & 157 & D & T & 159 & Z & T\\ \hline
161 & P & P & 163 & D & 3 & 165 & P & P & 167 & 4 & 4 & 169 & D & T\\ \hline
171 & P & P & 173 & P & P & 175 & Z & T & 177 & 3 & T & 179 & \textit{8} & \textit{8}\\ \hline
181 & D & T & 183 & S & E & 185 & P & P & 187 & Z & T & 189 & O & G\\ \hline
191 & 3 & L & 193 & 3 & A & 195 & Z & T & 197 & P & P & 199 & Z & T\\ \hline
201 & 3 & T & 203 & P & P & 205 & A & T & 207 & P & P & 209 & A & 4\\ \hline
211 & Z & T & 213 & D & 4 & 215 & P & P & 217 & D & T & 219 & D & E\\ \hline
221 & P & P & 223 & 3 & 3 & 225 & 3 & T & 227 & P & P & 229 & 3 & T\\ \hline
231 & Z & T & 233 & 4 & A & 235 & 3 & U & 237 & P & P & 239 & D & 4\\ \hline
241 & D & A & 243 & P & P & 245 & A & 4 & 247 & D & J & 249 & K & 4\\ \hline
251 & A & \textit{6} & 253 & A & 4 & 255 & P & T & 257 & 4 & A & 259 & A & J\\ \hline
261 & A & T & 263 & P & P & 265 & 3 & T & 267 & D & J & 269 & \textit{8} & \textit{8}\\ \hline
271 & Z & T & 273 & P & P & 275 & A & 4 & 277 & 3 & 5 & 279 & Z & T\\ \hline
281 & P & P & 283 & \textit{11} & \textit{11} & 285 & A & T & 287 & A & 4 & 289 & 3 & T\\ \hline
291 & P & P & 293 & P & P & 295 & 3 & B & 297 & P & T & 299 & 3 & 4\\ \hline
301 & A & T & 303 & 3 & 3 & 305 & 3 & 4 & 307 & Z & T & 309 & A & T\\ \hline
311 & \textit{10} & \textit{26} & 313 & X & T & 315 & P & P & 317 & \textit{6} & \textit{6} & 319 & A & B\\ \hline
321 & P & T & 323 & P & P & 325 & 4 & S & 327 & P & T & 329 & 4 & 4\\ \hline
331 & Z & T & 333 & P & P & 335 & 4 & 4 & 337 & 3 & T & 339 & Z & T\\ \hline
341 & A & 4 & 343 & A & 3 & 345 & A & 4 & 347 & \textit{16} & \textit{18} & 349 & 3 & 3\\ \hline
351 & Z & T & 353 & A & A & 355 & Z & T & 357 & P & P & 359 & 4 & 4\\ \hline
361 & 3 & A & 363 & P & P & 365 & P & T & 367 & Z & T & 369 & K & 4\\ \hline
371 & P & P & 373 & \textit{7} & \textit{7} & 375 & P & P & 377 & A & 4 & 379 & Z & T\\ \hline
381 & P & T & 383 & P & P & 385 & A & T & 387 & Z & T & 389 & \textit{20} & C\\ \hline
391 & A & B & 393 & P & P & 395 & P & P & 397 & D & \textit{5} & 399 & Z & T\\ \hline
401 & \textit{10} & A & 403 & A & 4 & 405 & P & T & 407 & P & P & 409 & 3 & A\\ \hline
411 & Z & T & 413 & 3 & 4 & 415 & Z & T & 417 & P & P & 419 & 3 & 4\\ \hline
421 & C & T & 423 & K & U & 425 & P & P & 427 & Z & T & 429 & B & T\\ \hline
431 & P & P & 433 & 3 & A & 435 & 3 & S & 437 & P & P & 439 & Z & T\\ \hline
441 & K & T & 443 & \textit{6} & \textit{6} & 445 & 3 & 3 & 447 & P & P & 449 & \textit{112} & A\\ \hline
451 & A & U & 453 & P & P & 455 & 3 & 4 & 457 & \textit{9} & A & 459 & 3 & U\\ \hline
461 & \textit{10} & \textit{10} & 463 & D & B & 465 & A & T & 467 & P & P & 469 & A & T\\ \hline
471 & Z & T & 473 & A & G & 475 & B & 4 & 477 & P & T & 479 & \textit{12} & \textit{12}\\ \hline
481 & 3 & T & 483 & P & P & 485 & 4 & 4 & 487 & \textit{5} & \textit{5} & 489 & 3 & T\\ \hline
491 & \textit{11} & \textit{41} & 493 & 3 & 3 & 495 & P & P & 497 & P & P & 499 & Z & T\\ \hline
501 & P & P & 503 & P & P & 505 & 3 & T & 507 & P & T & 509 & \textit{8} & \textit{8}\\ \hline
511 & Z & T & 513 & A & 4 & 515 & 3 & 4 & 517 & 3 & T & 519 & K & 4\\ \hline
521 & P & P & 523 & \textit{7} & \textit{7} & 525 & P & T & 527 & 3 & 4 & 529 & 3 & H\\ \hline
531 & Z & T & 533 & P & P & 535 & Z & T & 537 & \textit{5} & \textit{5} & 539 & A & 3\\ \hline
541 & 3 & 3 & 543 & 3 & U & 545 & P & P & 547 & P & T & 549 & 3 & T\\ \hline
551 & P & P & 553 & A & 3 & 555 & Z & T & 557 & \textit{8} & \textit{8} & 559 & Z & T\\ \hline
561 & P & P & 563 & P & P & 565 & 3 & T & 567 & P & P & 569 & 4 & A\\ \hline
571 & 3 & 3 & 573 & 3 & 3 & 575 & A & 4 & 577 & \textit{29} & T & 579 & 3 & U\\ \hline
581 & 3 & 4 & 583 & 3 & 3 & 585 & P & P & 587 & P & P & 589 & 3 & 4\\ \hline
591 & Z & T & 593 & P & P & 595 & 3 & 3 & 597 & 3 & T & 599 & \textit{8} & \textit{8}\\ \hline
601 & A & T & 603 & P & P & 605 & 3 & 4 & 607 & Z & T & 609 & K & T\\ \hline
611 & 4 & 4 & 613 & A & Q & 615 & P & T & 617 & P & P & 619 & Z & T\\ \hline
621 & K & 3 & 623 & 4 & 4 & 625 & 3 & T & 627 & 3 & U & 629 & 3 & \textit{16}\\ \hline
631 & D & \textit{17} & 633 & P & P & 635 & P & P & 637 & 3 & \textit{9} & 639 & Z & T\\ \hline
641 & \textit{6} & A & 643 & \textit{12} & \textit{25} & 645 & P & T & 647 & \textit{10} & \textit{10} & 649 & 3 & T\\ \hline
651 & Z & T & 653 & \textit{10} & \textit{10} & 655 & 3 & B & 657 & \textit{5} & \textit{5} & 659 & \textit{10} & \textit{33}\\ \hline
661 & 3 & T & 663 & B & U & 665 & P & P & 667 & 3 & \textit{41} & 669 & 3 & 3\\ \hline
671 & P & P & 673 & \textit{7} & A & 675 & P & P & 677 & P & P & 679 & 3 & B\\ \hline
681 & K & T & 683 & P & P & 685 & C & T & 687 & Z & T & 689 & 3 & \textit{8}\\ \hline
691 & Z & T & 693 & B & \textit{4} & 695 & 3 & \textit{4} & 697 & 3 & \textit{5} & 699 & 3 & 3\\ \hline
701 & P & P & 703 & A & S & 705 & P & T & 707 & \textit{4} & \textit{4} & 709 & \textit{11} & \textit{33}\\ \hline
711 & P & P & 713 & P & P & 715 & Z & T & 717 & 3 & T & 719 & \textit{4} & \textit{4}\\ \hline
721 & 3 & \textit{5} & 723 & 3 & 3 & 725 & \textit{6} & \textit{6} & 727 & Z & T & 729 & K & Y\\ \hline
731 & 3 & \textit{14} & 733 & \textit{12} & \textit{19} & 735 & P & P & 737 & \textit{60} & \textit{25} & 739 & \textit{11} & \textit{33}\\ \hline
741 & P & T & 743 & P & P & 745 & 3 & T & 747 & Z & T & 749 & \textit{12} & \textit{12}\\ \hline
751 & 3 & 3 & 753 & P & P & 755 & P & P & 757 & S & \textit{5} & 759 & 3 & U\\ \hline
761 & A & Q & 763 & A & \textit{41} & 765 & K & \textit{4} & 767 & P & P & 769 & 3 & A\\ \hline
771 & P & P & 773 & \textit{8} & \textit{8} & 775 & Z & T & 777 & 3 & T & 779 & 3 & \textit{16}\\ \hline
781 & A & 3 & 783 & 3 & 3 & 785 & 3 & \textit{33} & 787 & \textit{5} & M & 789 & K & 3\\ \hline
791 & P & P & 793 & 3 & 3 & 795 & 3 & 3 & 797 & P & P & 799 & Z & T\\ \hline
801 & P & T & 803 & 3 & \textit{12} & 805 & 3 & T & 807 & Z & T & 809 & \textit{12} & A\\ \hline
811 & Z & T & 813 & P & P & 815 & P & P & 817 & \textit{9} & \textit{9} & 819 & Z & T\\ \hline
821 & \textit{6} & \textit{6} & 823 & \textit{11} & B & 825 & P & P & 827 & P & P & 829 & 3 & T\\ \hline
831 & P & P & 833 & P & P & 835 & Z & T & 837 & P & P & 839 & \textit{8} & \textit{8}\\ \hline
841 & A & T & 843 & P & P & 845 & A & \textit{8} & 847 & Z & T & 849 & 3 & T\\ \hline
851 & \textit{14} & \textit{14} & 853 & 3 & 3 & 855 & Z & T & 857 & \textit{4} & A & 859 & 3 & 3\\ \hline
861 & 3 & T & 863 & \textit{4} & \textit{4} & 865 & 3 & \textit{9} & 867 & P & T & 869 & 3 & \textit{4}\\ \hline
871 & Z & T & 873 & P & P & 875 & P & P & 877 & 3 & T & 879 & K & U\\ \hline
881 & \textit{6} & A & 883 & \textit{7} & U & 885 & P & P & 887 & P & P & 889 & A & T\\ \hline
891 & K & 3 & 893 & P & P & 895 & Z & T & 897 & \textit{5} & \textit{5} & 899 & \textit{8} & \textit{8}\\ \hline
901 & 3 & T & 903 & A & \textit{4} & 905 & 3 & \textit{4} & 907 & \textit{5} & \textit{5} & 909 & 3 & \textit{4}\\ \hline
911 & P & P & 913 & \textit{11} & \textit{11} & 915 & P & P & 917 & 3 & \textit{6} & 919 & H & 3\\ \hline
921 & 3 & \textit{6} & 923 & P & P & 925 & 3 & T & 927 & \textit{4} & \textit{4} & 929 & \textit{12} & A\\ \hline
931 & Z & T & 933 & A & \textit{10} & 935 & P & P & 937 & 3 & T & 939 & Z & T\\ \hline
941 & \textit{6} & \textit{6} & 943 & 3 & B & 945 & P & T & 947 & \textit{6} & \textit{6} & 949 & 3 & 3\\ \hline
951 & P & T & 953 & \textit{14} & A & 955 & 3 & 3 & 957 & 3 & T & 959 & 3 & \textit{20}\\ \hline
961 & 3 & A & 963 & P & P & 965 & \textit{4} & \textit{4} & 967 & Z & T & 969 & K & \textit{8}\\ \hline
971 & \textit{6} & \textit{6} & 973 & 3 & \textit{7} & 975 & Z & T & 977 & P & P & 979 & \textit{5} & \textit{5}\\ \hline
981 & P & P & 983 & P & P & 985 & 3 & 3 & 987 & P & T & 989 & \textit{4} & \textit{4}\\ \hline
991 & 3 & 3 & 993 & S & \textit{4} & 995 & 3 & \textit{4} & 997 & 3 & T & 999 & Z & T\\ \hline
1001 & P & P & 1003 & 3 & \textit{15} & 1005 & P & P & 1007 & P & P & 1009 & \textit{23} & T\\ \hline
1011 & 3 & 3 & 1013 & P & P & 1015 & Z & T & 1017 & 3 & \textit{9} & 1019 & \textit{8} & \textit{8}\\ \hline
1021 & 3 & 3 & 1023 & P & P & 1025 & P & P & 1027 & Z & T & 1029 & 3 & 3\\ \hline
1031 & \textit{6} & \textit{6} & 1033 & 3 & A & 1035 & P & T & 1037 & 3 & \textit{8} & 1039 & 3 & 3\\ \hline
1041 & \textit{5} & T & 1043 & \textit{6} & \textit{6} & 1045 & 3 & T & 1047 & 3 & \textit{5} & 1049 & \textit{12} & A\\ \hline
1051 & \textit{13} & \textit{13} & 1053 & P & P & 1055 & P & P & 1057 & \textit{13} & T & 1059 & \textit{4} & \textit{4}\\ \hline
1061 & P & P & 1063 & \textit{31} & B & 1065 & P & T & 1067 & \textit{16} & \textit{16} & 1069 & 3 & T\\ \hline
1071 & P & T & 1073 & \textit{4} & \textit{4} & 1075 & 3 & 3 & 1077 & 3 & T & 1079 & 3 & \textit{16}\\ \hline
1081 & 3 & T & 1083 & 3 & 3 & 1085 & P & P & 1087 & \textit{25} & \textit{25} & 1089 & K & H\\ \hline
1091 & P & P & 1093 & \textit{31} & \textit{25} & 1095 & K & U & 1097 & \textit{4} & A & 1099 & Z & T\\ \hline
1101 & 3 & 3 & 1103 & $\cdot$ & \textit{41} & 1105 & 3 & T & 1107 & Z & T & 1109 & \textit{20} & \textit{20}\\ \hline
1111 & Z & T & 1113 & P & P & 1115 & \textit{4} & \textit{4} & 1117 & \textit{9} & \textit{9} & 1119 & Z & T\\ \hline
1121 & P & P & 1123 & A & \textit{7} & 1125 & K & 3 & 1127 & P & P & 1129 & \textit{7} & A\\ \hline
1131 & P & P & 1133 & 3 & \textit{4} & 1135 & Z & T & 1137 & P & T & 1139 & \textit{4} & G\\ \hline
1141 & 3 & T & 1143 & K & \textit{4} & 1145 & \textit{14} & \textit{14} & 1147 & Z & T & 1149 & K & T\\ \hline
1151 & P & P & 1153 & \textit{7} & A & 1155 & Z & T & 1157 & \textit{6} & \textit{6} & 1159 & 3 & \textit{5}\\ \hline
1161 & P & P & 1163 & P & P & 1165 & 3 & 3 & 1167 & Z & T & 1169 & \textit{16} & \textit{16}\\ \hline
1171 & Z & T & 1173 & P & P & 1175 & \textit{8} & \textit{8} & 1177 & \textit{5} & \textit{5} & 1179 & Z & T\\ \hline
1181 & P & P & 1183 & 3 & S & 1185 & K & 3 & 1187 & \textit{6} & \textit{6} & 1189 & 3 & T\\ \hline
1191 & Z & T & 1193 & \textit{4} & A & 1195 & Z & T & 1197 & P & T & 1199 & \textit{4} & \textit{4}\\ \hline
1201 & \textit{5} & T & 1203 & 3 & U & 1205 & \textit{22} & \textit{22} & 1207 & \textit{9} & F & 1209 & 3 & T\\ \hline
1211 & 3 & \textit{41} & 1213 & \textit{19} & \textit{19} & 1215 & K & U & 1217 & \textit{4} & A & 1219 & Z & T\\ \hline
1221 & K & T & 1223 & \textit{8} & \textit{8} & 1225 & 3 & S & 1227 & 3 & \textit{12} & 1229 & \textit{8} & \textit{8}\\ \hline
1231 & \textit{13} & B & 1233 & P & P & 1235 & 3 & \textit{4} & 1237 & 3 & T & 1239 & Z & T\\ \hline
1241 & 3 & \textit{6} & 1243 & \textit{27} & \textit{27} & 1245 & 3 & \textit{4} & 1247 & P & P & 1249 & \textit{7} & A\\ \hline
1251 & P & P & 1253 & P & P & 1255 & \textit{3} & \textit{3} & 1257 & \textit{6} & \textit{6} & 1259 & \textit{4} & \textit{4}\\ \hline
1261 & \textit{5} & T & 1263 & P & P & 1265 & P & P & 1267 & \textit{5} & \textit{5} & 1269 & \textit{3} & \textit{3}\\ \hline
1271 & \textit{6} & \textit{6} & 1273 & \textit{15} & \textit{15} & 1275 & P & T & 1277 & P & P & 1279 & Z & T\\ \hline
1281 & \textit{3} & \textit{3} & 1283 & \textit{12} & \textit{12} & 1285 & \textit{11} & \textit{11} & 1287 & P & P & 1289 & \textit{16} & A\\ \hline
1291 & \textit{7} & \textit{7} & 1293 & P & P & 1295 & P & P & 1297 & \textit{37} & T & 1299 & \textit{3} & \textit{3}\\ \hline
1301 & \textit{14} & Q & 1303 & \textit{7} & B & 1305 & \textit{4} & T & 1307 & P & P & 1309 & \textit{5} & T\\ \hline
1311 & Z & T & 1313 & \textit{26} & \textit{25} & 1315 & \textit{17} & \textit{17} & 1317 & \textit{25} & T & 1319 & \textit{12} & \textit{12}\\ \hline
1321 & \textit{3} & A & 1323 & \textit{7} & U & 1325 & \textit{72} & \textit{33} & 1327 & \textit{5} & \textit{5} & 1329 & \textit{3} & T\\ \hline
1331 & P & P & 1333 & \textit{3} & \textit{3} & 1335 & \textit{5} & \textit{5} & 1337 & P & P & 1339 & Z & T\\ \hline
1341 & K & \textit{14} & 1343 & \textit{4} & \textit{4} & 1345 & \textit{17} & T & 1347 & P & T & 1349 & \textit{44} & \textit{33}\\ \hline
1351 & \textit{15} & \textit{15} & 1353 & \textit{4} & \textit{4} & 1355 & P & P & 1357 & \textit{9} & T & 1359 & K & \textit{5}\\ \hline
1361 & P & P & 1363 & \textit{3} & \textit{3} & 1365 & \textit{4} & T & 1367 & \textit{4} & \textit{4} & 1369 & \textit{21} & A\\ \hline
1371 & P & T & 1373 & \textit{28} & \textit{25} & 1375 & Z & T & 1377 & P & T & 1379 & \textit{4} & \textit{4}\\ \hline
1381 & \textit{3} & \textit{3} & 1383 & P & P & 1385 & \textit{4} & \textit{4} & 1387 & \textit{5} & \textit{5} & 1389 & \textit{7} & T\\ \hline
1391 & P & P & 1393 & \textit{19} & \textit{19} & 1395 & Z & T & 1397 & \textit{12} & \textit{12} & 1399 & Z & T\\ \hline
1401 & K & T & 1403 & \textit{4} & \textit{4} & 1405 & C & T & 1407 & \textit{4} & \textit{4} & 1409 & \textit{4} & A\\ \hline
1411 & \textit{3} & \textit{3} & 1413 & P & P & 1415 & P & P & 1417 & A & T & 1419 & Z & T\\ \hline
1421 & P & P & 1423 & \textit{3} & \textit{3} & 1425 & B & G & 1427 & \textit{16} & \textit{16} & 1429 & \textit{11} & T\\ \hline
1431 & Z & T & 1433 & \textit{6} & A & 1435 & \textit{25} & \textit{25} & 1437 & \textit{6} & \textit{6} & 1439 & \textit{12} & \textit{12}\\ \hline
1441 & \textit{3} & \textit{3} & 1443 & \textit{4} & \textit{4} & 1445 & P & P & 1447 & \textit{133} & \textit{41} & 1449 & K & T\\ \hline
1451 & \textit{6} & \textit{6} & 1453 & \textit{35} & \textit{33} & 1455 & Z & T & 1457 & P & P & 1459 & Z & T\\ \hline
1461 & P & P & 1463 & P & P & 1465 & \textit{3} & \textit{3} & 1467 & P & P & 1469 & \textit{8} & \textit{8}\\ \hline
1471 & \textit{13} & \textit{13} & 1473 & \textit{3} & \textit{3} & 1475 & \textit{4} & \textit{4} & 1477 & \textit{113} & T & 1479 & Z & T\\ \hline
1481 & P & P & 1483 & \textit{3} & \textit{3} & 1485 & P & T & 1487 & \textit{12} & \textit{12} & 1489 & \textit{7} & A\\ \hline
1491 & K & \textit{3} & 1493 & \textit{4} & \textit{4} & 1495 & \textit{3} & B & 1497 & P & P & 1499 & \textit{16} & \textit{16}\\ \hline
1501 & A & T & 1503 & P & P & 1505 & \textit{8} & \textit{8} & 1507 & \textit{9} & \textit{9} & 1509 & K & \textit{3}\\ \hline
1511 & P & P & 1513 & \textit{7} & Q & 1515 & \textit{3} & \textit{3} & 1517 & P & P & 1519 & Z & T\\ \hline
1521 & K & T & 1523 & P & P & 1525 & \textit{5} & T & 1527 & \textit{13} & \textit{13} & 1529 & \textit{16} & \textit{16}\\ \hline
1531 & Z & T & 1533 & P & P & 1535 & \textit{10} & \textit{10} & 1537 & \textit{21} & \textit{21} & 1539 & \textit{4} & \textit{4}\\ \hline
1541 & P & P & 1543 & \textit{3} & \textit{3} & 1545 & \textit{7} & T & 1547 & \textit{8} & \textit{8} & 1549 & \textit{3} & \textit{3}\\ \hline
1551 & P & P & 1553 & P & P & 1555 & Z & T & 1557 & \textit{5} & \textit{5} & 1559 & \textit{4} & \textit{4}\\ \hline
1561 & \textit{3} & T & 1563 & Z & T & 1565 & \textit{18} & \textit{18} & 1567 & \textit{57} & \textit{41} & 1569 & \textit{5} & T\\ \hline
1571 & \textit{10} & \textit{10} & 1573 & \textit{3} & \textit{3} & 1575 & P & P & 1577 & \textit{6} & \textit{6} & 1579 & \textit{5} & \textit{5}\\ \hline
1581 & P & P & 1583 & \textit{8} & \textit{8} & 1585 & \textit{7} & T & 1587 & \textit{4} & \textit{4} & 1589 & \textit{4} & \textit{4}\\ \hline
1591 & Z & T & 1593 & \textit{3} & \textit{3} & 1595 & P & P & 1597 & \textit{13} & \textit{13} & 1599 & K & B\\ \hline
1601 & \textit{14} & A & 1603 & \textit{3} & \textit{3} & 1605 & \textit{4} & T & 1607 & P & P & 1609 & \textit{5} & T\\ \hline
1611 & Z & T & 1613 & P & P & 1615 & Z & T & 1617 & \textit{8} & \textit{8} & 1619 & \textit{4} & \textit{4}\\ \hline
1621 & \textit{3} & \textit{3} & 1623 & P & P & 1625 & \textit{4} & \textit{4} & 1627 & Z & T & 1629 & \textit{5} & T\\ \hline
1631 & \textit{6} & \textit{6} & 1633 & \textit{3} & \textit{3} & 1635 & K & \textit{6} & 1637 & P & P & 1639 & \textit{17} & B\\ \hline
1641 & P & P & 1643 & P & P & 1645 & \textit{3} & \textit{3} & 1647 & \textit{6} & \textit{6} & 1649 & \textit{48} & \textit{33}\\ \hline
1651 & Z & T & 1653 & K & \textit{7} & 1655 & P & P & 1657 & A & T & 1659 & \textit{5} & U\\ \hline
1661 & \textit{6} & \textit{6} & 1663 & \textit{11} & \textit{11} & 1665 & P & T & 1667 & \textit{28} & \textit{25} & 1669 & \textit{5} & \textit{5}\\ \hline
1671 & \textit{3} & B & 1673 & P & P & 1675 & \textit{3} & \textit{3} & 1677 & \textit{9} & \textit{9} & 1679 & \textit{4} & \textit{4}\\ \hline
1681 & \textit{5} & T & 1683 & K & U & 1685 & \textit{4} & \textit{4} & 1687 & Z & T & 1689 & K & \textit{15}\\ \hline
1691 & P & P & 1693 & \textit{7} & \textit{7} & 1695 & P & T & 1697 & \textit{8} & A & 1699 & \textit{3} & \textit{3}\\ \hline
1701 & P & P & 1703 & \textit{6} & \textit{6} & 1705 & \textit{5} & \textit{5} & 1707 & P & T & 1709 & \textit{16} & \textit{16}\\ \hline
1711 & \textit{3} & B & 1713 & \textit{4} & \textit{4} & 1715 & P & P & 1717 & \textit{9} & T & 1719 & \textit{3} & \textit{3}\\ \hline
1721 & P & P & 1723 & S & \textit{7} & 1725 & P & T & 1727 & P & P & 1729 & \textit{3} & T\\ \hline
1731 & Z & T & 1733 & \textit{14} & \textit{14} & 1735 & Z & T & 1737 & P & P & 1739 & \textit{4} & \textit{4}\\ \hline
1741 & \textit{5} & T & 1743 & P & P & 1745 & \textit{4} & \textit{4} & 1747 & \textit{5} & \textit{5} & 1749 & \textit{4} & \textit{4}\\ \hline
1751 & \textit{10} & \textit{10} & 1753 & \textit{11} & A & 1755 & P & P & 1757 & P & P & 1759 & Z & T\\ \hline
1761 & P & P & 1763 & \textit{6} & \textit{6} & 1765 & \textit{5} & T & 1767 & Z & T & 1769 & \textit{76} & \textit{25}\\ \hline
1771 & Z & T & 1773 & \textit{7} & \textit{7} & 1775 & \textit{14} & \textit{14} & 1777 & \textit{29} & A & 1779 & Z & T\\ \hline
1781 & \textit{6} & \textit{6} & 1783 & \textit{7} & \textit{7} & 1785 & \textit{4} & \textit{4} & 1787 & \textit{4} & \textit{4} & 1789 & \textit{15} & \textit{15}\\ \hline
1791 & Z & T & 1793 & \textit{4} & \textit{4} & 1795 & \textit{7} & \textit{7} & 1797 & P & T & 1799 & \textit{8} & \textit{8}\\ \hline
1801 & A & A & 1803 & P & P & 1805 & P & P & 1807 & Z & T & 1809 & K & T\\ \hline
1811 & P & P & 1813 & \textit{3} & \textit{3} & 1815 & \textit{3} & \textit{3} & 1817 & \textit{8} & \textit{8} & 1819 & Z & T\\ \hline
1821 & P & P & 1823 & \textit{4} & W & 1825 & \textit{7} & \textit{7} & 1827 & P & P & 1829 & \textit{24} & \textit{24}\\ \hline
1831 & \textit{15} & \textit{15} & 1833 & P & P & 1835 & \textit{58} & \textit{41} & 1837 & \textit{9} & T & 1839 & Z & T\\ \hline
1841 & \textit{10} & \textit{10} & 1843 & \textit{19} & \textit{19} & 1845 & K & \textit{3} & 1847 & \textit{8} & \textit{8} & 1849 & \textit{5} & T\\ \hline
1851 & Z & T & 1853 & P & P & 1855 & Z & T & 1857 & \textit{9} & \textit{9} & 1859 & \textit{8} & \textit{8}\\ \hline
1861 & C & T & 1863 & P & P & 1865 & P & P & 1867 & Z & T & 1869 & \textit{3} & \textit{3}\\ \hline
1871 & \textit{34} & \textit{34} & 1873 & \textit{3} & A & 1875 & P & P & 1877 & P & P & 1879 & \textit{3} & \textit{3}\\ \hline
1881 & P & T & 1883 & \textit{6} & \textit{6} & 1885 & \textit{21} & T & 1887 & P & P & 1889 & \textit{4} & A\\ \hline
1891 & \textit{11} & S & 1893 & \textit{6} & \textit{6} & 1895 & \textit{4} & \textit{4} & 1897 & \textit{5} & T & 1899 & Z & T\\ \hline
1901 & P & P & 1903 & \textit{7} & B & 1905 & K & \textit{7} & 1907 & \textit{10} & \textit{10} & 1909 & \textit{3} & \textit{3}\\ \hline
1911 & P & T & 1913 & \textit{12} & A & 1915 & \textit{3} & \textit{3} & 1917 & \textit{4} & T & 1919 & \textit{4} & \textit{4}\\ \hline
1921 & \textit{5} & \textit{5} & 1923 & P & P & 1925 & P & P & 1927 & Z & T & 1929 & \textit{12} & \textit{12}\\ \hline
1931 & P & P & 1933 & \textit{23} & \textit{23} & 1935 & K & U & 1937 & \textit{14} & \textit{14} & 1939 & Z & T\\ \hline
1941 & \textit{3} & T & 1943 & \textit{6} & \textit{6} & 1945 & \textit{3} & T & 1947 & \textit{4} & \textit{4} & 1949 & \textit{4} & \textit{4}\\ \hline
1951 & \textit{3} & B & 1953 & \textit{4} & \textit{4} & 1955 & \textit{6} & \textit{6} & 1957 & \textit{9} & \textit{9} & 1959 & Z & T\\ \hline
1961 & \textit{10} & \textit{10} & 1963 & \textit{7} & \textit{7} & 1965 & \textit{7} & T & 1967 & P & P & 1969 & \textit{97} & \textit{33}\\ \hline
1971 & P & P & 1973 & \textit{4} & \textit{4} & 1975 & \textit{5} & B & 1977 & P & P & 1979 & \textit{4} & \textit{4}\\ \hline
1981 & \textit{5} & \textit{5} & 1983 & \textit{4} & \textit{4} & 1985 & \textit{8} & Q & 1987 & \textit{41} & \textit{33} & 1989 & B & \textit{5}\\ \hline
1991 & P & P & 1993 & \textit{15} & A & 1995 & Z & T & 1997 & \textit{6} & \textit{6} & 1999 & \textit{3} & B\\ \hline
2001 & \textit{3} & T & 2003 & P & P & 2005 & \textit{7} & \textit{7} & 2007 & Z & T & 2009 & \textit{4} & \textit{4}\\ \hline
2011 & Z & T & 2013 & K & \textit{3} & 2015 & P & P & 2017 & \textit{25} & A & 2019 & \textit{4} & U\\ \hline
2021 & \textit{10} & \textit{10} & 2023 & \textit{3} & \textit{3} & 2025 & K & T & 2027 & \textit{8} & \textit{8} & 2029 & \textit{3} & T\\ \hline
2031 & P & P & 2033 & \textit{8} & \textit{8} & 2035 & \textit{5} & \textit{5} & 2037 & P & T & 2039 & \textit{24} & \textit{24}\\ \hline
2041 & \textit{17} & \textit{17} & 2043 & P & P & 2045 & P & P & 2047 & Z & T & 2049 & K & \textit{4}\\ \hline
2051 & \textit{18} & \textit{18} & 2053 & \textit{7} & \textit{7} & 2055 & P & P & 2057 & \textit{4} & \textit{4} & 2059 & \textit{35} & \textit{33}\\ \hline
2061 & P & P & 2063 & \textit{8} & \textit{8} & 2065 & \textit{3} & T & 2067 & Z & T & 2069 & \textit{12} & \textit{12}\\ \hline
2071 & \textit{3} & B & 2073 & P & P & 2075 & \textit{4} & \textit{4} & 2077 & \textit{5} & T & 2079 & Z & T\\ \hline
2081 & \textit{6} & A & 2083 & \textit{35} & \textit{25} & 2085 & \textit{4} & \textit{4} & 2087 & \textit{4} & \textit{4} & 2089 & \textit{7} & T\\ \hline
2091 & P & P & 2093 & \textit{4} & \textit{4} & 2095 & \textit{3} & \textit{3} & 2097 & P & P & 2099 & \textit{8} & \textit{8}\\ \hline
2101 & \textit{3} & T & 2103 & K & \textit{3} & 2105 & P & P & 2107 & \textit{13} & \textit{13} & 2109 & \textit{3} & T\\ \hline
2111 & P & P & 2113 & \textit{3} & A & 2115 & Z & T & 2117 & P & P & 2119 & \textit{5} & \textit{5}\\ \hline
2121 & \textit{6} & T & 2123 & \textit{4} & \textit{4} & 2125 & \textit{21} & \textit{21} & 2127 & Z & T & 2129 & \textit{8} & A\\ \hline
2131 & Z & T & 2133 & K & \textit{4} & 2135 & P & P & 2137 & \textit{9} & T & 2139 & K & U\\ \hline
2141 & P & P & 2143 & \textit{19} & B & 2145 & \textit{3} & T & 2147 & \textit{4} & \textit{4} & 2149 & \textit{3} & T\\ \hline
2151 & \textit{3} & \textit{3} & 2153 & \textit{6} & A & 2155 & \textit{3} & \textit{3} & 2157 & P & P & 2159 & \textit{4} & \textit{4}\\ \hline
2161 & \textit{5} & A & 2163 & \textit{4} & \textit{4} & 2165 & \textit{6} & \textit{6} & 2167 & \textit{41} & \textit{41} & 2169 & \textit{3} & T\\ \hline
2171 & \textit{14} & \textit{14} & 2173 & \textit{3} & \textit{3} & 2175 & P & T & 2177 & P & P & 2179 & Z & T\\ \hline
2181 & \textit{29} & \textit{29} & 2183 & P & P & 2185 & \textit{7} & I & 2187 & P & T & 2189 & \textit{4} & \textit{4}\\ \hline
2191 & \textit{5} & \textit{5} & 2193 & \textit{6} & \textit{6} & 2195 & P & P & 2197 & \textit{73} & \textit{33} & 2199 & Z & T\\ \hline
2201 & P & P & 2203 & \textit{3} & \textit{3} & 2205 & P & T & 2207 & \textit{4} & \textit{4} & 2209 & \textit{5} & A\\ \hline
2211 & Z & T & 2213 & \textit{4} & \textit{4} & 2215 & \textit{5} & \textit{5} & 2217 & P & P & 2219 & \textit{24} & \textit{24}\\ \hline
2221 & \textit{13} & T & 2223 & K & B & 2225 & \textit{8} & \textit{8} & 2227 & \textit{5} & \textit{5} & 2229 & K & T\\ \hline
2231 & P & P & 2233 & \textit{3} & \textit{3} & 2235 & \textit{4} & \textit{4} & 2237 & \textit{230} & \textit{33} & 2239 & \textit{3} & B\\ \hline
2241 & P & T & 2243 & P & P & 2245 & \textit{3} & T & 2247 & Z & T & 2249 & \textit{4} & \textit{4}\\ \hline
2251 & \textit{5} & \textit{5} & 2253 & P & P & 2255 & \textit{8} & \textit{8} & 2257 & \textit{5} & T & 2259 & Z & T\\ \hline
2261 & P & P & 2263 & \textit{739} & \textit{41} & 2265 & P & P & 2267 & P & P & 2269 & \textit{11} & \textit{11}\\ \hline
2271 & \textit{5} & B & 2273 & P & P & 2275 & Z & T & 2277 & \textit{9} & \textit{9} & 2279 & \textit{900} & \textit{41}\\ \hline
2281 & \textit{17} & T & 2283 & \textit{4} & \textit{4} & 2285 & \textit{4} & \textit{4} & 2287 & \textit{29} & \textit{29} & 2289 & \textit{3} & \textit{3}\\ \hline
2291 & \textit{30} & \textit{30} & 2293 & \textit{78} & \textit{33} & 2295 & \textit{8} & B & 2297 & P & P & 2299 & Z & T\\ \hline
2301 & P & P & 2303 & \textit{4} & \textit{4} & 2305 & \textit{3} & \textit{3} & 2307 & P & P & 2309 & \textit{4} & \textit{4}\\ \hline
2311 & Z & T & 2313 & K & \textit{3} & 2315 & \textit{4} & \textit{4} & 2317 & \textit{5} & \textit{5} & 2319 & Z & T\\ \hline
2321 & P & P & 2323 & \textit{3} & \textit{3} & 2325 & \textit{4} & T & 2327 & \textit{6} & \textit{6} & 2329 & \textit{5} & T\\ \hline
2331 & P & P & 2333 & \textit{118} & \textit{33} & 2335 & \textit{3} & B & 2337 & \textit{17} & T & 2339 & \textit{4} & \textit{4}\\ \hline
2341 & \textit{25} & \textit{25} & 2343 & P & P & 2345 & \textit{8} & \textit{8} & 2347 & \textit{21} & \textit{21} & 2349 & \textit{5} & \textit{5}\\ \hline
2351 & P & P & 2353 & \textit{7} & \textit{7} & 2355 & P & P & 2357 & \textit{6} & \textit{6} & 2359 & \textit{17} & \textit{17}\\ \hline
2361 & \textit{10} & T & 2363 & \textit{18} & \textit{18} & 2365 & \textit{3} & T & 2367 & P & T & 2369 & \textit{136} & \textit{25}\\ \hline
2371 & \textit{9} & \textit{9} & 2373 & P & P & 2375 & \textit{10} & \textit{10} & 2377 & \textit{9} & A & 2379 & \textit{3} & \textit{3}\\ \hline
2381 & \textit{50} & \textit{33} & 2383 & \textit{7} & \textit{7} & 2385 & P & P & 2387 & P & P & 2389 & \textit{15} & \textit{15}\\ \hline
2391 & K & \textit{5} & 2393 & \textit{4} & A & 2395 & Z & T & 2397 & P & T & 2399 & \textit{8} & \textit{8}\\ \hline
2401 & \textit{3} & T & 2403 & K & U & 2405 & P & P & 2407 & Z & T & 2409 & \textit{4} & T\\ \hline
2411 & P & P & 2413 & \textit{27} & \textit{27} & 2415 & \textit{3} & \textit{3} & 2417 & \textit{4} & A & 2419 & \textit{23} & \textit{23}\\ \hline
2421 & \textit{5} & \textit{5} & 2423 & \textit{4} & \textit{4} & 2425 & \textit{27} & \textit{27} & 2427 & \textit{6} & \textit{6} & 2429 & \textit{16} & \textit{16}\\ \hline
2431 & Z & T & 2433 & \textit{3} & \textit{3} & 2435 & P & P & 2437 & \textit{5} & \textit{5} & 2439 & Z & T\\ \hline
2441 & \textit{42} & A & 2443 & \textit{3} & \textit{3} & 2445 & K & T & 2447 & P & P & 2449 & \textit{5} & \textit{5}\\ \hline
2451 & P & P & 2453 & P & P & 2455 & Z & T & 2457 & B & T & 2459 & \textit{4} & \textit{4}\\ \hline
2461 & \textit{3} & \textit{3} & 2463 & P & P & 2465 & P & P & 2467 & Z & T & 2469 & \textit{3} & T\\ \hline
2471 & P & P & 2473 & \textit{31} & A & 2475 & B & U & 2477 & P & P & 2479 & Z & T\\ \hline
2481 & P & P & 2483 & P & P & 2485 & \textit{13} & T & 2487 & Z & T & 2489 & $\cdot$ & \textit{33}\\ \hline
2491 & \textit{3} & \textit{3} & 2493 & K & \textit{4} & 2495 & \textit{8} & \textit{8} & 2497 & \textit{5} & T & 2499 & K & \textit{3}\\ \hline
\end{longtable}
\endgroup
% --- end tables/tab_grid.tex ---

\FloatBarrier
% --- begin tables/tab_new.tex ---
\begin{table}[htbp]
\centering\small
\caption{Orders settled since May 2025.}
\label{tab:new}
\begin{tabular}{>{\raggedright\arraybackslash}p{7.3cm}>{\raggedright\arraybackslash}p{5.4cm}>{\raggedright\arraybackslash}p{3.0cm}}
\toprule
Orders & Construction & Found by \\
\midrule
\multicolumn{3}{l}{\emph{Skew}} \\[2pt]
52 orders $3(q+1)$, $q \equiv 3 \bmod 8$ (code K); 1800, 4344, 4632, 7272 & Theorem~\ref{thm:skew-3q} & Kumar \cite{Kumar2026paper, Kumar2026} \\
8136, 8376, 9816, 9960 & Theorem~\ref{thm:skew-3q} & Kumar \cite{Kumar2026paper} \\
46 orders $4v$, $v$ odd (code A) & GS difference families with multipliers & Kumar \\
1716, 1900, 2652, 2772, 5700, 7956, 9828, 9900 & Theorem~\ref{thm:seberry} with new ingredients & Kumar \\
1528, 2216, 2392, 4712 & GS arrays of negacyclic blocks & Kumar \\
3676 & GS difference family with multipliers & Schumer \cite{Schumer2026} \\
356 & GS difference family, skew block with multipliers & Russo--Vincent \cite{RussoVincent2026} \\
808, 856, 1416, 2360, 2696, 3352, 5336, 7496, 9672 & bordered array of Wallis--Whiteman; 8-Williamson array of Kotsireas--Koukouvinos \cite{KotsireasKoukouvinos2008} & Russo--Vincent \\
2120, 4040, 5192, 5960, 6216 & bordered array, blocks from cyclotomic classes & Kline \cite{Kline2026skew, Kline2026quartics} \\
3480, 3640, 4216, 4648, 4840, 5016, 5096, 5560, 6232, 6952, 7336, 7368, 7672, 7784, 7960, 9272, 9688, 9800 & Theorem~\ref{thm:kline-qcm}, $k = p + 1$, $p \equiv 5 \bmod 8$ & Kline \cite{Kline2026twofield} \\
2440, 4120, 5032, 5240, 5512, 5576, 5768, 5848, 6072, 6280, 6424, 6920, 7240, 7544, 8024, 8296, 8632, 9064, 9880, 9928 & Theorem~\ref{thm:kline-qcm}, $k = 2t$ & Kline \cite{Kline2026twofield, Kline2026oddpowers, Kline2026skew146} \\
9776 & Theorem~\ref{thm:wallis-product}: a skew Hadamard matrix of order $188$ \cite{Djokovic188} and an amicable pair of order $52$ & Kumar \\
\midrule
\multicolumn{3}{l}{\emph{Symmetric}} \\[2pt]
57 orders $4q$, $q \equiv 1 \bmod 8$ (code A) & Theorem~\ref{thm:sym-q1} & Kumar \\
27 orders $4(q+2)$, $q \equiv 5 \bmod 8$ (code B) & Theorem~\ref{thm:sym-ky} & Kumar; Zaitsev et al.\ \cite{Zaitsev2026} \\
404, 596, 1556 & Theorem~\ref{thm:sym-pgp} & Kumar \\
532, 732, 876 & propus difference families with multipliers & Kumar \\
260 & Theorem~\ref{thm:bordered-propus}, quaternary Legendre pair \cite{Verma2026lp} & Kumar \\
4828, 5700 & Theorem~\ref{thm:od-plug} & Kumar \\
756, 1892, 4556 & Theorem~\ref{thm:od-plug} & \DJ okovi\'c \cite{Djokovic2025} \\
940 & Corollary~\ref{cor:q+2} with the conference matrix of order $118$ & Ho \cite{BrouwerSRGtables} \\
8740 & Theorem~\ref{thm:od-plug}, iterated & Kline \cite{Kline2026} \\
2744, 4312 & Theorem~\ref{thm:od-plug} with $q = 7$, iterated twice & this paper, after \cite{Kline2026} \\
988, 1036, 1068 & propus-type array, rows tied by a multiplier & Russo--Vincent \\
2116, 4356 & Wallis--Whiteman \cite[Cor.~17]{WallisWhiteman1972} with the conference matrices of orders $46$ \cite{Mathon1978} and $66$ \cite{Gritsenko2021}, published before the census & Kline \cite{Kline2026census} \\
612, 1300, 1740, 1804, 2812, 3532, 4732, 4900, 7564 & Theorem~\ref{thm:spence-williamson}; Corollary~\ref{cor:q+2}, published before the census & this paper \\
\bottomrule
\end{tabular}
\end{table}
% --- end tables/tab_new.tex ---

\begin{table}[htbp]
\centering\small
\caption{Sources for the codes D (Goethals--Seidel difference families with a skew block) and L (propus difference families), published before the census.}
\label{tab:sources}
\begin{tabular}{l>{\raggedright\arraybackslash}p{7.2cm}>{\raggedright\arraybackslash}p{7.2cm}}
\toprule
Code & Source & Values of $v$ \\
\midrule
D & \DJ okovi\'c \cite{Djokovic1992a} & 67, 113, 127, 157, 163, 181, 241 \\
D & \DJ okovi\'c \cite{Djokovic1992b} & 37, 43 \\
D & \DJ okovi\'c \cite{Djokovic1992c} & 39, 49, 65, 93, 121, 129, 133, 217, 219, 267 \\
D & \DJ okovi\'c \cite{Djokovic1994} & 81, 103, 151, 169, 463 \\
D & \DJ okovi\'c \cite{Djokovic188} & 47, 97 \\
D & \DJ okovi\'c \cite{Djokovic436} & 109, 145, 247 \\
D & Fletcher, Koukouvinos and Seberry \cite{FletcherKoukouvinosSeberry2004} & 59 \\
D & \DJ okovi\'c, Golubitsky and Kotsireas \cite{DjokovicGolubitskyKotsireas} & 213, 631 \\
D & \DJ okovi\'c and Kotsireas \cite{DjokovicKotsireas2016} & 239 \\
D & \DJ okovi\'c \cite{Djokovic2023skew} & 69, 73 \\
D & \DJ okovi\'c \cite{Djokovic2024} & 397 \\
\midrule
L & Di Matteo, \DJ okovi\'c and Kotsireas \cite{DiMatteoDjokovicKotsireas2015} & 29, 43 \\
L & Balonin, \DJ okovi\'c and Karbovskiy \cite{BaloninDjokovicKarbovskiy2018} & 47, 73, 113 \\
L & Abuzin, Balonin, \DJ okovi\'c and Kotsireas \cite{AbuzinBaloninDjokovicKotsireas2019} & 59 \\
L & Balonin and \DJ okovi\'c \cite{BaloninDjokovic2018} & 67, 103, 109, 151 \\
L & \DJ okovi\'c \cite{Djokovic2022} & 127, 191 \\
L & \DJ okovi\'c \cite{Djokovic2023skew} & 93 \\
\bottomrule
\end{tabular}
\end{table}

\end{document}